\documentclass[reqno,11pt]{amsart}

\usepackage{amsmath,amsthm,amsfonts,amssymb}
\usepackage[margin=1in]{geometry}
\usepackage{parskip}
\usepackage[shortlabels]{enumitem}
\usepackage[dvipsnames]{xcolor}
\usepackage{ytableau}
\usepackage[
  maxbibnames=5,
  giveninits=true,
  sorting=nyt,
  style=numeric,
  doi=false,
  url=false,
  isbn=false
]{biblatex}
\usepackage{hyperref}

\hypersetup{
  colorlinks=true,
  citecolor=red,
  pdftitle={Alternant extraction in diagonal symmetric ideals},
  pdfauthor={Anna Escofet, Cordian Riener, Hugues Verdure},
  pdfkeywords={alternant ideals, Specht ideals, symmetric group, diagonal action, determinantal ideals, infinite symmetric group, multivariate Vandermonde determinants},
  pdfcreator={\LaTeX}
}

\newcommand{\C}{\mathbb C}
\newcommand{\K}{\mathbb K}
\newcommand{\N}{\mathbb N}
\newcommand{\fP}{\mathfrak{P}}
\newcommand{\balpha}{\boldsymbol{\alpha}}
\newcommand{\bbeta}{\boldsymbol{\beta}}

\renewcommand{\leq}{\leqslant}
\renewcommand{\geq}{\geqslant}

\DeclareMathOperator{\codim}{codim}
\DeclareMathOperator{\csupp}{csupp}
\DeclareMathOperator{\GL}{GL}
\DeclareMathOperator{\len}{len}
\DeclareMathOperator{\Mon}{Mon}
\DeclareMathOperator{\rad}{rad}
\DeclareMathOperator{\rank}{rank}
\DeclareMathOperator{\sgn}{sgn}
\DeclareMathOperator{\sh}{sh}
\DeclareMathOperator{\Span}{span}
\DeclareMathOperator{\spe}{sp}
\DeclareMathOperator{\Spec}{Spec}
\DeclareMathOperator{\SYT}{SYT}
\DeclareMathOperator{\Tab}{Tab}

\theoremstyle{plain}
\newtheorem{thm}{Theorem}[section]
\newtheorem{lemma}[thm]{Lemma}
\newtheorem{prop}[thm]{Proposition}
\newtheorem{corollary}[thm]{Corollary}
\newtheorem{mainthm}{Theorem}

\theoremstyle{definition}
\newtheorem{definition}[thm]{Definition}
\newtheorem{example}[thm]{Example}

\theoremstyle{remark}
\newtheorem{remark}[thm]{Remark}

\ytableausetup{centertableaux,boxsize=1.5em}

\title{Alternant extraction in diagonal symmetric ideals}

\author{Anna Escofet}
\author{Cordian Riener}
\author{Hugues Verdure}
\address{Department of Mathematics and Statistics, UiT -- The Arctic University of Norway, 9037 Tromsø, Norway}
\email{anna.e.pacreu@uit.no}
\email{cordian.riener@uit.no}
\email{hugues.verdure@uit.no}
\date{}
\begin{document}
\begin{abstract}
We prove an extraction theorem for symmetric ideals in $m$ sets of $n$ variables over any field $\mathbb{K}$, under the diagonal action of $S_n$. We introduce alternant ideals, a natural generalization of Specht ideals in $\mathbb{K}[x_1,\dots,x_n]$, and we show that, under certain assumptions, diagonal symmetric ideals contain such ideals. We characterize the varieties of alternant ideals in terms of points lying on common hypersurfaces of bounded degree. When $\mathbb{K}=\mathbb{C}$, each alternant ideal is generated by the lowest degree component of its corresponding diagonal Specht ideal. For $n=\infty$ and the infinite symmetric group $S_\infty$, the result holds without any assumption.
\end{abstract} 
\maketitle
\section{Introduction}
Consider the symmetric group $S_n$ acting on the polynomial ring $\mathcal{R}_{m,n}:=\C[\mathbf{x}_1,\dots,\mathbf{x}_m]$, with $\mathbf{x}_r:=(x_{r,1},\dots,x_{r,n})$, by the diagonal action, $\sigma\cdot x_{r,i}=x_{r,\sigma(i)}$. An ideal $I\subseteq\mathcal{R}_{m,n}$ is \emph{$S_n$-invariant} if $\sigma\cdot f\in I$ for all $f\in I$ and $\sigma\in S_n$. For infinitely many variables, consider the infinite symmetric group $S_\infty:=\bigcup_{n\geq1}S_n$, the group of permutations of $\{1,2,3,\dots\}$ that move only finitely many numbers, acting on the polynomial ring $\mathcal{R}_{m,\infty}:=\C[\mathbf{x}_1,\dots,\mathbf{x}_m]$, with $\mathbf{x}_r:=(x_{r,1},x_{r,2},x_{r,3},\dots)$, by permuting the variables in the same way, $\sigma\cdot x_{r,i}=x_{r,\sigma(i)}$. An ideal $I\subseteq\mathcal{R}_{m,\infty}$ is \emph{$S_\infty$-invariant} if $\sigma\cdot f\in I$ for all $f\in I$ and $\sigma\in S_\infty$. Every polynomial involves only finitely many variables, so if $I$ is $S_\infty$-invariant, then $I\cap\mathcal{R}_{m,n}$ is an $S_n$-invariant ideal of $\mathcal{R}_{m,n}$ for every $n$. The ring $\mathcal{R}_{m,\infty}$ is not Noetherian, but every $S_\infty$-invariant ideal is generated by finitely many polynomials and all their $S_\infty$ permutations \cite{Co67,cohen,AH07}.

The $S_\infty$-invariant prime ideals of $\mathcal{R}_{m,\infty}$ were studied in \cite{KUMMER202528}. In this paper we study which polynomials an $S_n$-invariant ideal of $\mathcal{R}_{m,n}$ must contain, and which polynomials an $S_\infty$-invariant ideal of $\mathcal{R}_{m,\infty}$ must contain, and in turn what this means for their zero sets. For $m=1$, this question is answered in~\cite{moustrou2021symmetric} for $S_n$-invariant ideals, in terms of Specht ideals.

The irreducible representations of the symmetric group $S_n$ are indexed by partitions $\lambda \vdash n$ and denoted by $S^\lambda$. They can be realized concretely as $S_n$-modules in the polynomial ring $\mathcal{R}_{1,n}=\C[x_1,\dots,x_n]$ via Specht polynomials~\cite{specht1935irreduziblen}.
The \emph{Specht ideal} $I_\lambda\subseteq\mathcal{R}_{1,n}$ is the ideal generated by the Specht polynomials of shape $\lambda$, which are products of Vandermonde determinants (see Section~\ref{sec:spechtideals}). Specht ideals have been studied by Moustrou, Riener and Verdure in~\cite{moustrou2021symmetric}. These are $S_n$-invariant ideals whose zero set can be characterized as $V_\lambda = \bigcup_{\mu \not\trianglelefteq \lambda} H_\mu$, where $H_\mu$ is the set of points in $\C^n$ that have exactly $\len(\mu)$ distinct coordinates with multiplicities $\mu_1,\dots,\mu_{\len(\mu)}$. In \cite[Proposition~2]{moustrou2021symmetric}, the authors proved that if an $S_n$-invariant ideal $I\subseteq\mathcal{R}_{1,n}$ contains a polynomial with highest homogeneous component of low degree and small coordinate support compared to $n$, then $I$ contains many Specht ideals (see Proposition~\ref{prop:MRVprop2}). Since $V(I)\subseteq V_\lambda$ for each of these Specht ideals $I_\lambda$, this forces the points in $V(I)$ to have equal coordinates.

In~\cite{escofet2026diagonalspechtidealsvarieties}, we introduced the diagonal Specht ideals $I_\lambda\subseteq\mathcal{R}_{m,n}$, generated by the $\lambda$-isotypic component of $\mathcal{R}_{m,n}$. A point $P\in(\C^m)^n$ is an $m\times n$ matrix. We call its columns $\mathbf{u}_{\bullet,1},\dots,\mathbf{u}_{\bullet,n}\in\C^m$ its coordinate points, and $S_n$ permutes them. The zero sets of $I_\lambda$ are also characterized as $V_\lambda=\bigcup_{\mu\not\trianglelefteq\lambda}H_\mu$, where in this case $H_\mu$ is the set of points in $(\C^m)^n$ that have exactly $\len(\mu)$ distinct coordinate points in $\C^m$ with multiplicities $\mu_1,\dots,\mu_{\len(\mu)}$.

Proposition~\ref{prop:MRVprop2} cannot be generalized naively to $\mathcal{R}_{m,n}$, replacing Specht ideals by diagonal Specht ideals. When $m\geq2$, a polynomial of low degree and small coordinate support in an $S_n$-invariant ideal $I$ does not force points in $V(I)$ to have equal coordinate points (see Example~\ref{ex:specht}). In this paper we define the alternant polynomials, which will be the analogues in $\mathcal{R}_{m,n}$ of the Vandermonde determinants of Proposition~\ref{prop:MRVprop2}. The common zeros of the alternant polynomials in degree $e$ are the points $P\in(\C^m)^n$ whose coordinate points lie on a common hypersurface of degree at most $e$ (Proposition~\ref{prop:oneblock}).

The same holds for infinitely many variables (Proposition~\ref{prop:Vinfty}). In \cite[Example~3.20]{KUMMER202528}, the authors proved that for $m\geq2$ and $e\geq 1$, the polynomials that vanish on these points form an $S_\infty$-invariant prime ideal. We show that every nonzero $S_\infty$-invariant prime ideal of $\mathcal{R}_{m,\infty}$ contains one of these prime ideals (Example~\ref{ex:KR}).

Some results in this paper hold for any field $\K$, and some require algebraic closedness and characteristic $0$. This will be specified. From now on, $\mathcal{R}_{m,n}$ and $\mathcal{R}_{m,\infty}$ denote the corresponding polynomial rings over $\K$.

\subsection*{Main results}
Our first result extends Proposition~\ref{prop:MRVprop2} to $\mathcal{R}_{m,n}$ for $m\geq1$. For $e\in\N_{>0}$, let $\mathcal{B}_{m,e}:=\{\bbeta\in\N^m:|\bbeta|\leq e\}$ and $N_{m,e}:=|\mathcal{B}_{m,e}|$ be the number of monomials of degree at most $e$ in $m$ variables, and let $C\subseteq[n]$ with $|C|=N_{m,e}$. We define the \emph{alternant polynomial of $C$ in degree $e$} as the determinant $\Delta_{m,e}(C):=\det\left(\mathbf{x}_{\bullet,i}^{\bbeta}\right)_{\substack{\bbeta\in\mathcal{B}_{m,e}\\i\in C}}$. 

Let $S$ be a finite index set, and $\mathbf{e}=(e_i)_{i\in S}$ be a family with $e_i\in \N_{>0}$ and $\sum_{i\in S}N_{m,e_i}\leq n$. The \emph{alternant ideal} of type $\mathbf{e}$ is
    \begin{equation*}
        \mathcal{A}_{m,n}(\mathbf{e}):=\left\langle\prod_{i\in S}\Delta_{m,e_i}(C_i)\;\middle|\;C_i\subseteq[n],\,i\in S,\text{ pairwise disjoint},\ |C_i|=N_{m,e_i}\right\rangle\subseteq\mathcal{R}_{m,n}.
    \end{equation*}
These are the ideals that give the \emph{extraction} result. Given a polynomial $f$, its \emph{coordinate support} $\csupp(f)$ is the set of indices $i$ such that some $x_{r,i}$ appears in $f$.  The following theorem holds over any field $\K$. 

\begin{mainthm}\label{mainthm:extraction}
Let $I\subseteq\mathcal{R}_{m,n}$ be an $S_n$-invariant ideal. Let $f\in I$ be a polynomial of degree $d$, with highest homogeneous component $f_d$, and let $W:=\csupp(f_d)$. Let $p=\prod_{i\in S}\mathbf{x}_{\bullet,i}^{\balpha_i}$ be a monomial of $f_d$, where $S=\csupp(p)$, and set $e_i:=|\balpha_i|$ for $i\in S$, $\mathbf{e}:=(e_i)_{i\in S}$. Assume
\begin{equation*}
    |W|+\sum_{i\in S}(N_{m,e_i}-1)\leq n.
\end{equation*}
Then $\mathcal{A}_{m,n}(\mathbf{e})\subseteq I$ and a point $P=(\mathbf{u}_{\bullet,1},\dots,\mathbf{u}_{\bullet,n})$ lies in $V(\mathcal{A}_{m,n}(\mathbf{e}))$ if and only if for every family $(C_i)_{i\in S}$ of pairwise disjoint subsets of $[n]$ with $|C_i|=N_{m,e_i}$ there exists $i\in S$ such that the coordinate points $\mathbf{u}_{\bullet,j}$, $j\in C_i$, of $P$ lie on a common hypersurface of degree at most $e_i$.
\end{mainthm}
Our second result describes the alternant ideals in relation to the diagonal Specht ideals, and here $\K$ needs to be algebraically closed of characteristic $0$.
\begin{mainthm}\label{mainthm:specht}
Let $\mathbf{e}=(e_i)_{i\in S}$ with $\sum_{i\in S}N_{m,e_i}\leq n$, and let $\sh(\mathbf{e})$ be the partition with nontrivial columns of length $N_{m,e_i}$ and $n-\sum_{i\in S}N_{m,e_i}$ trivial columns. Then $\mathcal{A}_{m,n}(\mathbf{e})$ is the ideal generated by the nonzero homogeneous component of minimum degree of the diagonal Specht ideal $I_{\sh(\mathbf{e})}$. Moreover, $\mathcal{A}_{m,n}(\mathbf{e})$ is minimally generated, as an ideal, by a copy of the Specht module $S^{\sh(\mathbf{e})}$, with basis $\{\Delta_T\,\mid\,T\in\SYT(\sh(\mathbf{e}))\}$, where $\Delta_T:=\prod_{i\in S}\Delta_{m,e_i}(C_i)$, $(C_i)_{i\in S}$ being the nontrivial columns of the standard tableau $T$.
\end{mainthm}
Theorem~\ref{mainthm:extraction} is proved in Sections~\ref{sec:extraction} and~\ref{sec:varieties}: the inclusion $\mathcal{A}_{m,n}(\mathbf{e})\subseteq I$ is Theorem~\ref{thm:Amn(e)}, and the description of $V(\mathcal{A}_{m,n}(\mathbf{e}))$ is Proposition~\ref{prop:VA}. Theorem~\ref{mainthm:specht} is proved in Section~\ref{sec:specht}, where it is the combination of Theorem~\ref{thm:genmindeg}, Corollary~\ref{cor:oneSlambda} and Proposition~\ref{prop:mingens}.

In Section~\ref{sec:varieties} we also show that for a type with a single entry, $\mathbf{e}=(e)$, a point $P$ lies in $V(\mathcal{A}_{m,n}((e)))$ if and only if all its coordinate points lie on one common hypersurface of degree at most $e$ (Proposition~\ref{prop:oneblock}), and for $\K$ algebraically closed we compute the dimension of this variety (Corollary~\ref{cor:dim}) and show that $\mathcal{R}_{m,n}/\mathcal{A}_{m,n}((e))$ is Cohen--Macaulay (Remark~\ref{rem:CM}), which for $m=1$ was shown in \cite{WatanabeYanagawa2019}. In Section~\ref{sec:infty} we consider the ring $\mathcal{R}_{m,\infty}$ in infinitely many variables with the action of the infinite symmetric group $S_\infty$, as in~\cite{KUMMER202528}. There Theorem~\ref{mainthm:extraction} holds with no numerical condition (Corollary~\ref{cor:infinite} and Proposition~\ref{prop:Vinfty}), and every nonzero $S_\infty$-invariant prime ideal that contains a nonzero polynomial of degree $d$ contains the alternant ideal of type $(d)$ (Corollary~\ref{cor:primes}). For $\K$ algebraically closed and uncountable and $m\geq2$, we deduce that there is no minimal nonzero $S_\infty$-invariant prime ideal, in contrast to the case $m=1$ (Example~\ref{ex:KR}).

\section{Preliminaries}\label{sec:prelim}
Let $n\geq1$. A \emph{partition} $\lambda$ of $n$, $\lambda\vdash n$, is a finite sequence $(\lambda_1,\dots,\lambda_\ell)$ with $\lambda_1\geq \cdots\geq \lambda_\ell>0$, we call $\ell$ the length of $\lambda$ and we write $\len(\lambda)=\ell$. By convention $\lambda_k=0$ for $k>\ell$.
Given $\lambda,\mu\vdash n$, we say that $\lambda$ \emph{dominates} $\mu$, and write $\mu\trianglelefteq\lambda$, if $\sum_{i=1}^k\mu_i\leq\sum_{i=1}^k\lambda_i$ for all $k\geq1$.
For a partition $\lambda\vdash n$, a \emph{Young diagram} of shape $\lambda$ is the left-justified array of boxes with $\lambda_i$ boxes in the $i$-th row from the top. A \emph{tableau} of shape $\lambda$ is a filling of these boxes with the numbers $1,\dots,n$, each appearing exactly once. A tableau is \emph{standard} if its entries increase along every row and down every column. We write $\Tab(\lambda)$ and $\SYT(\lambda)$ for the sets of tableaux and of standard tableaux of shape $\lambda$. We call a column of a tableau \emph{trivial} if it has exactly one box, and \emph{nontrivial} if it has more than one. The \emph{conjugate} of $\lambda$ is the partition whose Young diagram is the transpose of the Young diagram of $\lambda$, denoted $\lambda^\perp\vdash n$. We have $\lambda^\perp_k=|\{i\mid\lambda_i\geq k\}|$.

We write $\N=\{0,1,2,\dots\}$ and $\N_{>0}:=\N\setminus\{0\}$. Let $[n]:=\{1,\dots,n\}$, and let $\K$ be a field. For $C\subseteq[n]$, we denote by $S_C$ the symmetric group on $C$, $S_C\subseteq S_n$, and by
\begin{equation*}
\alpha_C:=\sum_{\sigma\in S_C}\sgn(\sigma)\sigma\in\K[S_n]
\end{equation*}
the \emph{antisymmetrizer of $C$}.
For a family $\mathbf{C}=(C_i)_{i\in S}$ of pairwise disjoint subsets of $[n]$, we define the \emph{antisymmetrizer of $\mathbf{C}$} as
\begin{equation*}
\alpha_{\mathbf{C}}:=\prod_{i\in S}\alpha_{C_i}\in\K[S_n],
\end{equation*}
where the antisymmetrizers $\alpha_{C_i}$ commute since the $C_i$ are pairwise disjoint.

Let $m\geq1$, and $X:=(x_{r,i})_{r\in[m],\,i\in[n]}$ be an $m\times n$ matrix of variables, let $\mathbf{x}_r:=(x_{r,1},\dots,x_{r,n})$ and $\mathbf{x}_{\bullet,i}:=(x_{1,i},\dots,x_{m,i})^T$ denote the $r$-th row and the $i$-th column of $X$, respectively, and let $\mathcal{R}_{m,n}:=\K[\mathbf{x}_1,\dots,\mathbf{x}_m]$ be the polynomial ring in the entries of $X$. 
The symmetric group $S_n$ acts on $\mathcal{R}_{m,n}$ by permuting the columns of $X$, that is, for $\sigma\in S_n$, $\sigma\cdot \mathbf{x}_{\bullet,i}:=\mathbf{x}_{\bullet,\sigma(i)}$, and the general linear group $\GL_m:=\GL_m(\K)$ acts by linear substitutions among the rows, for  $g=(g_{sr})\in\GL_m$, $g\cdot x_{r,i}:=\sum_{s=1}^m g_{sr}\,x_{s,i}$, equivalently $g\cdot\mathbf{x}_{\bullet,i}=g^T\mathbf{x}_{\bullet,i}$. Both actions extend to $\K$-algebra automorphisms of $\mathcal{R}_{m,n}$ and commute, so $\GL_m\times S_n$ acts on $\mathcal{R}_{m,n}$. For $m=1$ we write $\mathcal{R}_{1,n}=\K[\mathbf{x}]$ with $x_i:=x_{1,i}$, and for $m=2$ we write $\mathcal{R}_{2,n}=\K[\mathbf{x},\mathbf{y}]$ with $x_i:=x_{1,i}$ and $y_i:=x_{2,i}$.

Given a point $P=(\mathbf{u}_{\bullet, 1},\dots,\mathbf{u}_{\bullet, n})\in(\K^m)^n$, we call $\mathbf{u}_{\bullet,i}$, $i\in[n]$, the \emph{coordinate points of $P$}, and for an ideal $I\subseteq\mathcal{R}_{m,n}$, $V(I):=\{P\in(\K^m)^n\,\mid\,f(P)=0\text{ for all }f\in I\}$.

We denote the monic monomials of $\mathcal{R}_{m,n}$ by $\Mon(\mathcal{R}_{m,n})$, and the monic monomials of $\mathcal{R}_{m,n}$ of degree $d$ by $\Mon_d(\mathcal{R}_{m,n})$. For a polynomial $f\in\mathcal{R}_{m,n}$, $\Mon(f)$ are the monic monomials of $f$.
For $\balpha=(\alpha_1,\dots,\alpha_m)\in\mathbb{N}^m$, $i\in[n]$ we define $\mathbf{x}_{\bullet,i}^{\balpha}:=x_{1,i}^{\alpha_1}\cdots x_{m,i}^{\alpha_m}$ and  $|\balpha|:=\alpha_1+\cdots+\alpha_m$. Every $p=\prod_{r=1}^m\prod_{i=1}^n x_{r,i}^{\alpha_{r,i}}\in\Mon(\mathcal{R}_{m,n})$ can be written as $p=\prod_{i=1}^n\mathbf{x}_{\bullet,i}^{\boldsymbol{\alpha}_i}$ with $\balpha_i=(\alpha_{1,i},\dots,\alpha_{m,i})$. We call $\boldsymbol{\alpha}_i$ the $i$-\emph{multiexponent} of $p$. Note that $\deg(p)=\sum_{i=1}^n|\boldsymbol{\alpha}_i|$. The \emph{coordinate support} of $p=\prod_{i=1}^n\mathbf{x}_{\bullet,i}^{\balpha_i}\in\Mon(\mathcal{R}_{m,n})$ is $\csupp(p):=\{i\in[n]\mid\balpha_i\neq\mathbf{0}\}$, and the coordinate support of a polynomial $f\in\mathcal{R}_{m,n}$ is $\csupp(f):=\bigcup_{p\in\Mon(f)}\csupp(p)$.

\section{Specht ideals and diagonal Specht ideals}\label{sec:spechtideals}
In $\mathcal{R}_{1,n}$, for a tableau $T$ of shape $\lambda$ with columns $C_1,\dots,C_{\lambda_1}$, we define the \emph{Specht polynomial associated to $T$} as
\begin{equation*}
\spe_T := \prod_{j=1}^{\lambda_1} \Delta_{C_j},
\qquad\text{where}\qquad
\Delta_{C} := \prod_{\substack{a<b\\ a,b\in C}} (x_a - x_b),
\end{equation*}
and the \emph{Specht ideal of shape $\lambda$} as $I_\lambda:=\langle\spe_T,\,T\in\Tab(\lambda)\rangle$.

\begin{definition}\label{def:sh(p)}
    Let $p=\prod_{i=1}^nx_i^{\alpha_i}\in\Mon(\mathcal{R}_{1,n})$ with $\csupp(p)=S$, $\deg(p)=d$ and assume $|S|+d\leq n$. Then we define the \emph{shape of $p$} as the partition $\sh(p)\vdash n$ which has columns of length $\alpha_i+1$ for $i\in S$, and $n-d-|S|$ columns of length $1$, arranged in order of decreasing length.
\end{definition}

The purpose of this paper is to extend the following result in $\mathcal{R}_{1,n}$ to $\mathcal{R}_{m,n}$ for $m\geq1$.
\begin{prop}[{\cite[Proposition~2 and Appendix~A]{moustrou2021symmetric}}]\label{prop:MRVprop2}
Let $I\subseteq\mathcal{R}_{1,n}$ be an $S_n$-invariant ideal, and assume that there exists $f\in I$ of degree $d$, with highest degree homogeneous component $f_d$, such that $|\csupp(f_d)|+d\leq n$. Then $I_{\sh(p)}\subseteq I$ for every $p\in\Mon(f_d)$.
\end{prop}
From now on in this section, $\K$ is algebraically closed and of characteristic $0$.

We call $\mathcal{D}_{m,n}:=\{P\in(\K^m)^n:\mathbf{u}_{\bullet,j}=\mathbf{u}_{\bullet,k}\text{ for some }j\neq k\}$ the \emph{big diagonal}.

For $\mu\vdash n$, $H_\mu\subseteq (\K^m)^n$ is the set of $P\in(\K^m)^n$ with exactly $\len(\mu)$ distinct coordinate points with multiplicities $\mu_1,\dots,\mu_{\len(\mu)}$. We say that $P\in(\K^m)^n$ has \emph{type} $\mu$ if $P\in H_\mu$. Notice that $\{H_\mu,\,\mu\vdash n\}$ partitions $(\K^m)^n$.
For $\lambda\vdash n$, let $S^\lambda$ be the irreducible representation of $S_n$ indexed by $\lambda$ \cite{S01}, and let $\mathcal{R}_{m,n,\lambda}$ be the $\lambda$-isotypic component of $\mathcal{R}_{m,n}$, that is, the sum of all $S_n$-submodules of $\mathcal{R}_{m,n}$ isomorphic to $S^\lambda$. We define the \emph{diagonal Specht ideal} of shape $\lambda$ as $I_\lambda:=\left\langle \mathcal{R}_{m,n,\lambda}\right\rangle$. We also define $V_\lambda$ as the set of zeros of $I_\lambda$, $V_\lambda:=V(I_\lambda)$. For $m=1$ this is the Specht ideal of shape $\lambda$ defined above \cite[Proposition~3.3]{escofet2026diagonalspechtidealsvarieties}.

The following result characterizes $V_\lambda$ completely.

\begin{thm}[{\cite[Theorem~4.8]{escofet2026diagonalspechtidealsvarieties}}]\label{thm:varieties}
For every $\lambda\vdash n$, $V_\lambda=\bigcup_{\mu\not\trianglelefteq\lambda}H_\mu$.
\end{thm}

\begin{lemma}\label{lem:bigdiagonal}
Let $I\subseteq\mathcal{R}_{m,n}$ be an ideal such that $V(I)\not\subseteq \mathcal{D}_{m,n}$. Then $I_\lambda\not\subseteq\rad(I)$ for every $\lambda\vdash n$.
In particular, $I_\lambda\not\subseteq I$ for every $\lambda\vdash n$.
\end{lemma}

\begin{proof}
    Let $P\in V(I)\setminus \mathcal{D}_{m,n}$, that is, $P$ is a point in $V(I)$ with $n$ distinct coordinate points, or equivalently $P \in H_{(1^n)}$, so that the type of $P$ is $(1^n)$. Let $\lambda\vdash n$. Since $(1^n)\trianglelefteq\lambda$, by Theorem~\ref{thm:varieties} we have $P\notin V_\lambda=\bigcup_{\mu\not\trianglelefteq\lambda}H_\mu$. Hence $V(I)\not\subseteq V_\lambda=V(I_\lambda)$, and therefore $I_\lambda\not\subseteq\rad(I)$, since $V(I)=V(\rad(I))$. In particular, $I_\lambda\not\subseteq I$, since $I\subseteq\rad(I)$.
\end{proof}

We first notice that Proposition~\ref{prop:MRVprop2} cannot be generalized naively to $\mathcal{R}_{m,n}$, replacing Specht ideals by diagonal Specht ideals. By Lemma~\ref{lem:bigdiagonal}, if $P\in V(I)$ for some $P\in H_{(1^n)}$, then $I$ contains no diagonal Specht ideal. In the following example we see a $\GL_2(\K)\times S_n$-invariant ideal that contains a polynomial of degree $2$ with coordinate support of size $2$, but no diagonal Specht ideal.

\begin{example}\label{ex:specht}
Let $m=2$, $\mathcal{R}_{2,n}=\K[\mathbf{x},\mathbf{y}]$, and consider the ideal
\begin{equation*}
I=\left\langle x_iy_j-x_jy_i\;\middle|\;1\leq i<j\leq n\right\rangle .
\end{equation*}
It is $S_n$-invariant. It is also $\GL_2(\K)$-invariant since for $g\in\GL_2(\K)$,
\begin{equation*}
\det\left(g^T\begin{pmatrix}x_i&x_j\\y_i&y_j\end{pmatrix}\right)=\det\left(g^T\right)\det\left(\begin{pmatrix}x_i&x_j\\y_i&y_j\end{pmatrix}\right)
\end{equation*}
and $\det\left(g^T\right)\in\K\setminus\{0\}$.
The polynomial $f=x_1y_2-x_2y_1\in I$ has degree $2$ and coordinate support $\{1,2\}$, so $I$ satisfies the hypotheses of Proposition~\ref{prop:extraction} as soon as $n\geq6$ (see Lemma~\ref{lem:equivhyp}).
Now consider $P=((u_1,v_1),\dots,(u_n,v_n))\in(\K^2)^n$ with $(u_i,v_i)=(i,i)$. Then $u_iv_j-u_jv_i=ij-ji=0$ for all $i,j$, so $P\in V(I)$, and the coordinate points $(u_i,v_i)$ are pairwise distinct, so $V(I)\not\subseteq \mathcal{D}_{2,n}$ and, by Lemma~\ref{lem:bigdiagonal}, $I$ contains no diagonal Specht ideal.
\end{example}

The example shows that in $\mathcal{R}_{m,n}$, $m\geq2$, a polynomial of low degree and small coordinate support in an $S_n$-invariant ideal $I$ does not force points in $V(I)$ to have equal coordinate points. We will see in Section~\ref{sec:varieties} what the geometry of $V(I)$ is when $m\geq 2$.

\section{Alternant polynomials}\label{sec:alternants}
In this section we define the alternant polynomials, which vanish exactly on the points $P\in(\K^m)^n$ whose coordinate points lie on a common hypersurface of bounded degree (Remark~\ref{rem:unisolvent}). These polynomials will be the analogues in $\mathcal{R}_{m,n}$ of the Vandermonde determinants of Proposition~\ref{prop:MRVprop2}.

Let $e\in\N$, and define
\begin{equation*}
    \mathcal{B}_{m,e}:=\{\bbeta\in\N^m:\,|\bbeta|\leq e\},\qquad N_{m,e}:=|\mathcal{B}_{m,e}|,\qquad D_{m,e}:=\sum_{\bbeta\in\mathcal{B}_{m,e}}|\bbeta|.
\end{equation*}
Since there are $\binom{m+k-1}{k}$ elements of $\N^m$ of degree $k$, we have
\begin{equation*}
    N_{m,e}=\sum_{k=0}^{e}\binom{m+k-1}{k}=\binom{m+e}{e},\quad
    D_{m,e}=\sum_{k=1}^{e}k\binom{m+k-1}{k}=m\binom{m+e}{m+1}.
\end{equation*}
\begin{remark}\label{rem:mindeg}
    Note that for $e\in\N_{>0}$ and $\Gamma\subseteq\N^m$ with $|\Gamma|=N_{m,e}$, $\sum_{\bbeta\in\Gamma}|\bbeta|\geq D_{m,e}$ with equality if and only if $\Gamma=\mathcal{B}_{m,e}$, since every multiexponent outside $\mathcal{B}_{m,e}$ has degree at least $e+1$, strictly larger than the degree of any element of $\mathcal{B}_{m,e}$.
\end{remark}

\begin{definition}
    Let $e\in\N_{>0}$ and $C\subseteq[n]$. We define the \emph{alternant matrix of $C$ in degree $e$} as the $N_{m,e}\times |C|$ matrix
    \begin{equation*}
        \mathcal{E}_{m,e}(C):=\left(\mathbf{x}_{\bullet,i}^{\bbeta}\right)_{\substack{\bbeta\in\mathcal{B}_{m,e}\\i\in C}},
    \end{equation*}
    which has rows indexed by $\bbeta\in\mathcal{B}_{m,e}$ and columns indexed by $i\in C$. When $|C|=N_{m,e}$, we define the \emph{alternant polynomial of $C$ in degree $e$} as
    \begin{equation*}   \Delta_{m,e}(C):=\det\mathcal{E}_{m,e}(C).
    \end{equation*}
\end{definition}
Write $\mathcal{B}_{m,e}=\{\bbeta_1,\dots,\bbeta_{N_{m,e}}\}$ and $C=\{c_1,\dots,c_{N_{m,e}}\}$. The Leibniz expansion gives
\begin{equation*}
\Delta_{m,e}(C)=\sum_{\tau\in S_{N_{m,e}}}\sgn(\tau)\prod_{k=1}^{N_{m,e}}\mathbf{x}_{\bullet,c_k}^{\bbeta_{\tau(k)}},
\end{equation*}
and since all monomials are pairwise distinct, $\Delta_{m,e}(C)\neq0$.
Every term of $\Delta_{m,e}(C)$ is a product of one entry from each row, and the entries of the
row indexed by $\bbeta$ have degree $|\bbeta|$, so $\Delta_{m,e}(C)$ is homogeneous of degree
$D_{m,e}$. Changing the orderings of $\mathcal{B}_{m,e}$ and of $C$ changes $\Delta_{m,e}(C)$ by at most
a sign.
\begin{remark}\label{rem:unisolvent}
Let $e\in\N_{>0}$, $C\subseteq[n]$, and consider the evaluation of the alternant matrix of $C$ in degree $e$, $\mathcal{E}_{m,e}(C)$, at a point $P=(\mathbf{u}_{\bullet,1},\dots,\mathbf{u}_{\bullet,n})\in(\K^m)^n$,
\begin{equation*}
    \mathcal{E}_{m,e}(C)(P)=\left(\mathbf{u}_{\bullet,i}^{\bbeta}\right)_{\substack{\bbeta\in\mathcal{B}_{m,e}\\i\in C}},
    \end{equation*}
    and the rows of $\mathcal{E}_{m,e}(C)(P)$ are linearly dependent if and only if there exist coefficients $c_{\bbeta}\in\K$, not all $0$, such that $\sum_{\bbeta\in\mathcal{B}_{m,e}}c_{\bbeta}\mathbf{u}_{\bullet,i}^{\bbeta}=0$ for all $i\in C$. Define the polynomial $g:=\sum_{\bbeta\in\mathcal{B}_{m,e}}c_{\bbeta}\mathbf{t}^{\bbeta}\in\K[t_1,\dots,t_m]$. Then $g\neq0$, $\deg(g)\leq e$ and $g(\mathbf{u}_{\bullet,i})=0$ for all $i\in C$, and conversely, every such polynomial gives coefficients as above. Therefore, $\rank
    \mathcal{E}_{m,e}(C)(P)<N_{m,e}$ if and only if the coordinate points $\mathbf{u}_{\bullet,i}$, $i\in C$, lie on a common hypersurface of degree at most $e$.
    If $|C|=N_{m,e}$, $\Delta_{m,e}(C)(P)=0$ if and only if the coordinate points $\mathbf{u}_{\bullet,i}$, $i\in C$, lie on a common hypersurface of degree at most $e$.
    Let $g\in\K[t_1,\dots,t_m]$, $g\neq0$, $\deg(g)\leq e$, and $V(g):=\{\mathbf{u}\in\K^m\,\mid\,g(\mathbf{u})=0\}$. We call $V(g)$ a \emph{hypersurface of degree at most $e$}. Here $g$ may be reducible, or a nonzero constant with $V(g)=\emptyset$.
\end{remark}

\begin{remark}\label{rem:altpolm=1}
In $\mathcal{R}_{1,n}=\K[\mathbf{x}]$, we have
\begin{equation*}
 \mathcal B_{1,e}=\{0,1,\ldots,e\},
 \qquad
 N_{1,e}=e+1,\qquad D_{1,e}=\binom{e+1}{2},
\end{equation*}
and the alternant becomes the ordinary
Vandermonde polynomial:
\begin{equation*}
 \Delta_{1,e}(C)=\det(x_j^k)_{\substack{0\leq k\leq e\\j\in C}}=\pm\prod_{\substack{i,j\in C\\i<j}}(x_j-x_i),
\end{equation*}
and this shows that $\Delta_{1,e}(C)(P)=0$ if and only if $P=(u_1,\dots,u_n)$ has two equal coordinates $u_i=u_j$, $i\neq j$ in $C$.
For pairwise disjoint sets $C_i\subseteq[n]$, $i\in S$, with $|C_i|=e_i+1$, $\prod_{i\in S}\Delta_{1,e_i}(C_i)$
is, up to sign, the Specht polynomial of a tableau with nontrivial columns of lengths $e_i+1$, $i\in S$, with the remaining entries placed in columns of length $1$.
\end{remark}

\section{Alternant extraction}\label{sec:extraction}
In this section we prove Theorem~\ref{thm:Amn(e)}, which is the first part of Theorem~\ref{mainthm:extraction}.

The following lemma generalizes two identities in $\mathcal{R}_{1,n}=\K[\mathbf{x}]$ (see \cite[Chapter I, \S 3]{Macdonald1995}) and $\mathcal{R}_{2,n}=\K[\mathbf{x},\mathbf{y}]$ (see \cite{MR1839919}), respectively. For $(a_j,b_j)\in\N^2$, $j\in[n]$,
\begin{equation*}
    \alpha_{[n]}\cdot\prod_{j=1}^n x_j^{a_j}=\det\big(x_i^{a_j}\big)_{i,j\in[n]} ,\qquad
    \alpha_{[n]}\cdot\prod_{j=1}^n x_j^{a_j}y_j^{b_j}=\det\big(x_i^{a_j}y_i^{b_j}\big)_{i,j\in[n]},
\end{equation*}
where $\alpha_{[n]}$ is the antisymmetrizer of $[n]$. Note that the determinants do not depend, up to a sign, on the order chosen on $[n]$.

\begin{lemma}\label{lem:det}
Let $v=\prod_{j=1}^n\mathbf{x}_{\bullet,j}^{\balpha_j}\in\Mon(\mathcal{R}_{m,n})$. For a family $\mathbf{C}=(C_i)_{i\in S}$ of pairwise disjoint subsets of $[n]$, define $v':=\prod_{j\notin\bigcup_{i\in S}C_i}\mathbf{x}_{\bullet,j}^{\balpha_j}$. Then \begin{equation*}
    \alpha_{\mathbf{C}}\cdot v=v'\prod_{i\in S}\det\big(\mathbf{x}_{\bullet,k}^{\balpha_j}\big)_{j,k\in C_i}.
\end{equation*}
\end{lemma}
\begin{proof}
We can write $v=v'\prod_{i\in S}v_i$ with $v_i=\prod_{j\in C_i}\mathbf{x}_{\bullet,j}^{\balpha_j}$, then $\alpha_{\mathbf{C}}v=v'\prod_{i\in S}\alpha_{C_i}v_i$, since permutations in $S_{C_i}$ fix $v'$ and can only move indices in $C_i$, and these are disjoint. Furthermore, using the Leibniz formula,
\begin{equation*}
    \alpha_{C_i}\cdot v_i=\sum_{\tau\in S_{C_i}}\sgn(\tau)\prod_{j\in C_i}\mathbf{x}_{\bullet,\tau(j)}^{\balpha_j}=\det\big(\mathbf{x}_{\bullet,k}^{\balpha_j}\big)_{j,k\in C_i}.
\end{equation*}
Lastly, 
\begin{equation*}
        \alpha_{\mathbf{C}} v=v'\prod_{i\in S}\det\big(\mathbf{x}_{\bullet,k}^{\balpha_j}\big)_{j,k\in C_i}.
    \end{equation*}
\end{proof}

\begin{corollary}\label{cor:alpha0}
Let $C\subseteq[n]$, and $v=\prod_{j=1}^n\mathbf{x}_{\bullet,j}^{\balpha_j}\in\Mon(\mathcal{R}_{m,n})$. If there exist two indices $j_1,j_2\in C$, $j_1\neq j_2$, such that $\balpha_{j_1}=\balpha_{j_2}$, then $\alpha_{C}v=0$. Moreover, for a family $\mathbf{C}=(C_i)_{i\in S}$ of pairwise disjoint subsets of $[n]$, if the condition is satisfied for one $C_i$, then $\alpha_{\mathbf{C}}v=0$.
\end{corollary}
\begin{proof}
By Lemma~\ref{lem:det}, $\alpha_{\mathbf{C}}\cdot v=v'\prod_{i\in S}\det\big(\mathbf{x}_{\bullet,k}^{\balpha_j}\big)_{j,k\in C_i}$, and since $\balpha_{j_1}=\balpha_{j_2}$ for some $j_1\neq j_2$ in $C_i$, the rows $j_1$ and $j_2$ of $\big(\mathbf{x}_{\bullet,k}^{\balpha_j}\big)_{j,k\in C_i}$ are equal and $\det\big(\mathbf{x}_{\bullet,k}^{\balpha_j}\big)_{j,k\in C_i}=0$, therefore $\alpha_{\mathbf{C}}\cdot v=0$. The case of a single set $C$ is the family with one block.
\end{proof}

\begin{corollary}\label{cor:alternant}
Let $\mathbf{C}=(C_i)_{i\in S}$ be a family of pairwise disjoint subsets of $[n]$, let
$v=\prod_{j=1}^n\mathbf{x}_{\bullet,j}^{\balpha_j}\in\Mon(\mathcal{R}_{m,n})$, let
$v':=\prod_{j\notin\bigcup_{i\in S}C_i}\mathbf{x}_{\bullet,j}^{\balpha_j}$, and let $e_i\in\N_{>0}$ for $i\in S$. If for every $i\in S$ the map $j\mapsto\balpha_j$ is a bijection from $C_i$ to $\mathcal{B}_{m,e_i}$, then
\begin{equation*}
    \alpha_{\mathbf{C}}\cdot v=\pm\, v'\prod_{i\in S}\Delta_{m,e_i}(C_i).
\end{equation*}
\end{corollary}
\begin{proof}
By Lemma~\ref{lem:det}, $\alpha_{\mathbf{C}}\cdot v=v'\prod_{i\in S}\det\big(\mathbf{x}_{\bullet,k}^{\balpha_j}\big)_{j,k\in C_i}$. For $i\in S$, since $j\mapsto\balpha_j$ is a bijection from $C_i$ to $\mathcal{B}_{m,e_i}$, the rows of $\big(\mathbf{x}_{\bullet,k}^{\balpha_j}\big)_{j,k\in C_i}$ are the rows of $\big(\mathbf{x}_{\bullet,k}^{\bbeta}\big)_{\bbeta\in\mathcal{B}_{m,e_i},\,k\in C_i}$ reordered, so $\det\big(\mathbf{x}_{\bullet,k}^{\balpha_j}\big)_{j,k\in C_i}=\pm\Delta_{m,e_i}(C_i)$. Therefore $\alpha_{\mathbf{C}}\cdot v=\pm v'\prod_{i\in S}\Delta_{m,e_i}(C_i)$.
\end{proof}
\begin{lemma}\label{lem:degbound}
Let $\mathbf{C}=(C_i)_{i\in S}$ be a family of pairwise disjoint subsets of $[n]$ with $|C_i|=N_{m,e_i}$, and let $v\in\Mon(\mathcal{R}_{m,n})$. If $\alpha_{\mathbf{C}}\cdot v\neq0$, then
\begin{equation}\label{eq:bounddeg}
\deg(v)\geq\sum_{i\in S}D_{m,e_i},
\end{equation}
with equality if and only if $\csupp(v)\subseteq\bigcup_{i\in S}C_i$ and, for every $i\in S$, the multiexponents of $v$ at the indices of $C_i$ are exactly the elements of $\mathcal{B}_{m,e_i}$.
\end{lemma}
\begin{proof}
Write $v=\prod_{j=1}^n\mathbf{x}_{\bullet,j}^{\balpha_j}$, let
$v':=\prod_{j\notin\bigcup_{i\in S}C_i}\mathbf{x}_{\bullet,j}^{\balpha_j}$, and let $\deg_{C}(v)$ denote the degree of $v$ in the variables indexed by $C$, so that $\deg(v)=\sum_{i\in S} \deg_{C_i}(v)+\deg(v')$. Suppose $\alpha_{\mathbf{C}}\cdot v\neq0$, then by Corollary~\ref{cor:alpha0}, the multiexponents of $v$ are pairwise distinct in each $C_i$. By Remark~\ref{rem:mindeg}, $\deg_{C_i}(v)\geq D_{m,e_i}$ for every $i\in S$, and since the $C_i$ are pairwise disjoint, we have \eqref{eq:bounddeg}, with equality if and only if $\deg(v')=0$, that is $\csupp(v)\subseteq\bigcup_{i\in S}C_i$ and, for every $i\in S$, the multiexponents of $v$ at the indices of $C_i$ are exactly the elements of $\mathcal{B}_{m,e_i}$.
\end{proof}

There are two equivalent ways of describing the hypothesis of the main theorem.
\begin{lemma}\label{lem:equivhyp}
    Let $S\subseteq W\subseteq[n]$, and for $i\in S$, let $e_i\in \N_{>0}$. There exists a family $\mathbf{C}=(C_i)_{i\in S}$ of pairwise disjoint sets $C_i\subseteq[n]$ such that $i\in C_i$, $|C_i|=N_{m,e_i}$ and $C_i\setminus\{i\}\subseteq[n]\setminus W$ for every $i\in S$ if and only if
    \begin{equation}\label{eq:freshindices}
        |W|+\sum_{i\in S}(N_{m,e_i}-1)\leq n.
    \end{equation}
\end{lemma}
\begin{proof}
    Assume there exists such a family, then the sets $C_i\setminus\{i\}$, $i\in S$, are pairwise disjoint and contained in $[n]\setminus W$, with $|C_i\setminus\{i\}|=N_{m,e_i}-1$, and
    \begin{equation*}
        \sum_{i\in S}(N_{m,e_i}-1)\leq |[n]\setminus W|=n-|W|,
    \end{equation*}
    which gives \eqref{eq:freshindices}. Conversely, if \eqref{eq:freshindices} holds, take pairwise disjoint sets $B_i\subseteq[n]\setminus W$, $i\in S$, with $|B_i|=N_{m,e_i}-1$, and set $C_i:=B_i\cup\{i\}$. Then $i\in C_i$, $|C_i|=N_{m,e_i}$ and $C_i\setminus\{i\}=B_i\subseteq[n]\setminus W$, since $i\in S\subseteq W$, and the sets $C_i$ are pairwise disjoint, since the $B_i$ are pairwise disjoint and contained in $[n]\setminus W$ while the indices $i$ are distinct elements of $W$.
\end{proof}
 
\begin{prop}\label{prop:extraction}
Let $I\subseteq\mathcal{R}_{m,n}$ be an $S_n$-invariant ideal. Let $f\in I$ be a polynomial of degree $d$, with highest homogeneous component $f_d$, and let $W:=\csupp(f_d)$. Let $p=\prod_{i\in S}\mathbf{x}_{\bullet,i}^{\balpha_i}$ be a monomial of $f_d$, where $S=\csupp(p)$, and set $e_i:=|\balpha_i|$ for $i\in S$. 
Suppose that there exists a family $\mathbf{C}=(C_i)_{i\in S}$ of pairwise disjoint sets $C_i\subseteq[n]$ such that $i\in C_i$, $|C_i|=N_{m,e_i}$ and $C_i\setminus\{i\}\subseteq[n]\setminus W$ for every $i\in S$. Then
\begin{equation*}
\prod_{i\in S}\Delta_{m,e_i}(C_i)\in I.
\end{equation*}
\end{prop}
\begin{proof}
Let $c_p\neq0$ be the coefficient of $p$ in $f$. For $i\in S$, note that we have $\balpha_i\in\mathcal{B}_{m,e_i}$, and $|C_i\setminus\{i\}|=N_{m,e_i}-1=|\mathcal{B}_{m,e_i}\setminus\{\balpha_i\}|$, since $i\in C_i$ and $|C_i|=N_{m,e_i}$. For each $i\in S$, fix a bijection
\begin{equation*}
    \varphi_i:C_i\setminus\{i\}\to\mathcal{B}_{m,e_i}\setminus\{\balpha_i\},
\end{equation*}
and define
\begin{equation*}
q:=\prod_{i\in S}\prod_{j\in C_i\setminus\{i\}}\mathbf{x}_{\bullet,j}^{\varphi_i(j)}.
\end{equation*}

The monomial $q$ then has coordinate support $\csupp(q)\subseteq\bigcup_{i\in S}(C_i\setminus\{i\})$, which is contained in $[n]\setminus W$ by hypothesis and in particular contains no index of $S$, since $S\subseteq W$.

Since the exponents of $q$ at the indices of $C_i\setminus\{i\}$ are the elements of $\mathcal{B}_{m,e_i}\setminus\{\balpha_i\}$, each exactly once, for every $i\in S$, and $p$ is a monomial of $f_d$, we have
\begin{equation}\label{eq:degrees}
    \deg(q)=\sum_{i\in S}(D_{m,e_i}-e_i),\quad \deg(p)=\sum_{i\in S}e_i=d,\quad \deg(qp)=\deg(q)+\deg(p)=\sum_{i\in S}D_{m,e_i}.
\end{equation}

Since $I$ is an $S_n$-invariant ideal, $\alpha_{\mathbf{C}}(qf)\in I$. We want to compute
\begin{equation*}
    \alpha_{\mathbf{C}}(qf)=\sum_{u\in\Mon(f)}c_u\alpha_{\mathbf{C}}(qu),
\end{equation*} 
where $c_u$ is the coefficient of $u$ in $f$, by computing $c_u\alpha_{\mathbf{C}}(qu)$ for each $u\in\Mon(f)$. We will show that $\alpha_{\mathbf{C}}(qu)=0$ for every $u\in\Mon(f)$ with $u\neq p$.

Let $u\in\Mon(f)$ and suppose $\alpha_{\mathbf{C}}(qu)\neq0$, then by Lemma~\ref{lem:degbound}, $\deg(qu)\geq \sum_{i\in S}D_{m,e_i}$ with equality if and only if $\csupp(qu)\subseteq\bigcup_{i\in S}C_i$ and, for every $i\in S$, the multiexponents of $qu$ at the indices of $C_i$ are exactly the elements of $\mathcal{B}_{m,e_i}$.

First, if $\deg(u)<d$, then by \eqref{eq:degrees} $\deg(qu)=\deg(q)+\deg(u)<\deg(q)+d=\sum_{i\in S}D_{m,e_i}$, which contradicts \eqref{eq:bounddeg}. Therefore $\alpha_{\mathbf{C}}(qu)=0$.

Second, if $\deg(u)=d$ and $u\neq p$, then by \eqref{eq:degrees}, we have
\begin{equation*}
    \deg(qu)=\deg(q)+d=\sum_{i\in S}D_{m,e_i},
\end{equation*}
and we have equality in \eqref{eq:bounddeg}, that is $\csupp(qu)\subseteq\bigcup_{i\in S}C_i$ and, for every $i\in S$, the multiexponents of $qu$ at the indices of $C_i$ are exactly the elements of $\mathcal{B}_{m,e_i}$. 
Since $\deg(u)=d$, $u\in\Mon(f_d)$, $\csupp(u)\subseteq W$, and since $C_i\setminus\{i\}\subseteq[n]\setminus W$, the multiexponent of $qu$ at every $j\in C_i\setminus\{i\}$, $i\in S$, is $\varphi_i(j)$. The $\varphi_i(j)$, $j\in C_i\setminus\{i\}$, are the elements of $\mathcal{B}_{m,e_i}\setminus\{\balpha_i\}$, so the multiexponent of $qu$ at $i$ is $\balpha_i$. Since $i\notin\csupp(q)$, the multiexponent of $u$ at $i$ is $\balpha_i$, for every $i\in S$. Since $\deg(u)=\sum_{i\in S}|\balpha_i|=d$, we have $u=\prod_{i\in S}\mathbf{x}_{\bullet,i}^{\balpha_i}=p$, which contradicts $u\neq p$. Therefore $\alpha_{\mathbf{C}}(qu)=0$.

Therefore, $\alpha_{\mathbf{C}}(qf)=c_p\alpha_{\mathbf{C}}(qp)$.

Lastly, since
\begin{equation*}
    qp=\prod_{i\in S}\left(\mathbf{x}_{\bullet,i}^{\balpha_i}\prod_{j\in C_i\setminus\{i\}}\mathbf{x}_{\bullet,j}^{\varphi_i(j)}\right),
\end{equation*}
the maps $\psi_i:C_i\to\mathcal{B}_{m,e_i}$ defined by $i\mapsto \balpha_i$ for $i\in S$ and $\psi_i|_{C_i\setminus\{i\}}=\varphi_i$ are bijections, and $\csupp(qp)\subseteq\bigcup_{i\in S}C_i$. These are the hypotheses of Corollary~\ref{cor:alternant}, with $v'=1$, therefore $\alpha_{\mathbf{C}}(qp)=\pm\prod_{i\in S}\Delta_{m,e_i}(C_i)$, and since $c_p\neq0$, $\prod_{i\in S}\Delta_{m,e_i}(C_i)\in I$.
\end{proof}

Any other choice of bijection $\tilde\varphi_i:\,C_i\setminus\{i\}\to\mathcal{B}_{m,e_i}\setminus\{\balpha_i\}$ is of the form $\tilde\varphi_i=\varphi_i\circ\tau_i$ for some $\tau_i\in S_{C_i\setminus\{i\}}$. Let $\tau=\prod_{i\in S}\tau_i$, then
\begin{equation*}
\tilde q:=\prod_{i\in S}\prod_{j\in C_i\setminus\{i\}}\mathbf{x}_{\bullet,j}^{\tilde\varphi_i(j)}=\prod_{i\in S}\prod_{j\in C_i\setminus\{i\}}\mathbf{x}_{\bullet,j}^{\varphi_i\circ\tau_i(j)}=\prod_{i\in S}\prod_{j\in C_i\setminus\{i\}}\mathbf{x}_{\bullet,\tau_i^{-1}(j)}^{\varphi_i(j)}=\tau^{-1}\cdot q,
\end{equation*}
and the proof gives $\alpha_{\mathbf{C}}(\tilde qf)=c_p\alpha_{\mathbf{C}}(\tilde qp)$. Let $S_{\mathbf{C}}=\prod_{i\in S}S_{C_i}$ so that $\alpha_{\mathbf{C}}=\sum_{\sigma\in S_{\mathbf{C}}}\sgn(\sigma)\sigma$. Then we have
\begin{equation*}
    \alpha_{\mathbf{C}}\cdot\tau^{-1}=\sum_{\sigma\in S_{\mathbf{C}}}\sgn(\sigma)\sigma\cdot\tau^{-1}=\sum_{\rho\in S_{\mathbf{C}}}\sgn(\tau^{-1})\sgn(\rho)\rho=\sgn(\tau^{-1})\alpha_{\mathbf{C}},
\end{equation*}
and applying this to $\tilde qp=\tau^{-1}\cdot(qp)$ (since $\tau\cdot p=p$), we obtain $\alpha_{\mathbf{C}}(\tilde qp)=\alpha_{\mathbf{C}}(\tau^{-1} \cdot(qp))=\sgn(\tau)\alpha_{\mathbf{C}}(qp)$, therefore
\begin{equation*}
    \alpha_{\mathbf{C}}(\tilde qf)=c_p\alpha_{\mathbf{C}}(\tilde qp)=c_p\sgn(\tau)\alpha_{\mathbf{C}}(qp)=\sgn(\tau)\alpha_{\mathbf{C}}(qf),
\end{equation*}
and changing the bijections changes only a sign.

Note that the proof can use any monomial in $f_d$ for which a suitable family $\mathbf{C}$ exists, and that Proposition~\ref{prop:extraction} holds for any field $\K$. The proof for $m\geq1$ generalizes the argument in~\cite[Appendix~A]{moustrou2021symmetric}.

\begin{definition}\label{def:A}
    Let $S$ be a finite index set, and $\mathbf{e}=(e_i)_{i\in S}$ be a family with $e_i\in \N_{>0}$ and $\sum_{i\in S}N_{m,e_i}\leq n$. The \emph{alternant ideal} of type $\mathbf{e}$ is
    \begin{equation*}
        \mathcal{A}_{m,n}(\mathbf{e}):=\left\langle\prod_{i\in S}\Delta_{m,e_i}(C_i)\;\middle|\;C_i\subseteq[n],\,i\in S,\text{ pairwise disjoint},\ |C_i|=N_{m,e_i}\right\rangle\subseteq\mathcal{R}_{m,n}.
    \end{equation*}
\end{definition}

The ideal $\mathcal{A}_{m,n}(\mathbf{e})$ is $S_n$-invariant. Since $\Delta_{m,e}(C)$ is homogeneous of degree $D_{m,e}$, all generators of $\mathcal{A}_{m,n}(\mathbf{e})$ are homogeneous of degree $D_{\mathbf{e}}:=\sum_{i\in S}D_{m,e_i}$, and the alternant ideal is generated in one degree.

\begin{example}\label{ex:A}
    Consider, in $\mathcal{R}_{2,10}$, the monomials $p_1=x_1^2x_3$ and $p_2=x_1y_1x_3$. For both of these, $S=\{1,3\}$ and $\mathbf{e}=(e_1,e_3)$, with $e_1=2$, $e_3=1$, and $N_{2,2}=6$, $N_{2,1}=3$. Since $N_{2,2}+N_{2,1}\leq 10$, $\mathcal{A}_{2,10}(\mathbf{e})$ is defined, and it is generated by the products $\Delta_{2,2}(C_1)\Delta_{2,1}(C_3)$ with $C_1,C_3\subseteq[10]$ disjoint, $|C_1|=6$ and $|C_3|=3$, all of degree $D_{\mathbf{e}}=D_{2,2}+D_{2,1}=10$.
\end{example}

\begin{prop}\label{prop:e'}
    Let $\mathbf{e}=(e_i)_{i\in S}$, with $\sum_{i\in S}N_{m,e_i}\leq n$, and let $\mathbf{e}'=(e_i')_{i\in S}$ with $e_i'\in\N_{>0}$, $e_i'\leq e_i$ for all $i\in S$. Then $\sum_{i\in S}N_{m,e_i'}\leq n$ and $\mathcal{A}_{m,n}(\mathbf{e})\subseteq\mathcal{A}_{m,n}(\mathbf{e}')$.
\end{prop}
\begin{proof}
   The ideal $\mathcal{A}_{m,n}(\mathbf{e})$ is generated by $\prod_{i\in S}\Delta_{m,e_i}(C_i)$ with $C_i\subseteq[n]$, $i\in S$, pairwise disjoint and $|C_i|=N_{m,e_i}$. We want to show that for each family $(C_i)_{i\in S}$, $\prod_{i\in S}\Delta_{m,e_i}(C_i)$ is in $\mathcal{A}_{m,n}(\mathbf{e}')$.
   Since $e'_i\leq e_i$, $\mathcal{B}_{m,e'_i}\subseteq\mathcal{B}_{m,e_i}$ and $N_{m,e'_i}\leq N_{m,e_i}$ for all $i\in S$, so
   $\sum_{i\in S}N_{m,e'_i}\leq\sum_{i\in S}N_{m,e_i}\leq n$, and $\mathcal{A}_{m,n}(\mathbf{e}')$ is defined. Note that for any $C_i$, $|C_i|=N_{m,e_i}$, and any $C'_i\subseteq C_i$, $|C'_i|=N_{m,e'_i}$, $\mathcal{E}_{m,e'_i}(C'_i)$ is a submatrix of $\mathcal{E}_{m,e_i}(C_i)$ and expanding the determinant, we have
   \begin{equation*}
      \det\mathcal{E}_{m,e_i}(C_i)=\sum_{\substack{C'_i\subseteq C_i\\|C'_i|=N_{m,e'_i}}}\pm\det\mathcal{E}_{m,e'_i}(C'_i)\det\left(\mathbf{x}_{\bullet,j}^{\bbeta}\right)_{\substack{\bbeta\in\mathcal{B}_{m,e_i}\setminus\mathcal{B}_{m,e'_i}\\ j\in C_i\setminus C'_i}},
   \end{equation*}
   that is,
      \begin{equation*}
      \Delta_{m,e_i}(C_i)=\sum_{\substack{C'_i\subseteq C_i\\|C'_i|=N_{m,e'_i}}}\pm\Delta_{m,e'_i}(C'_i)\det\left(\mathbf{x}_{\bullet,j}^{\bbeta}\right)_{\substack{\bbeta\in\mathcal{B}_{m,e_i}\setminus\mathcal{B}_{m,e'_i}\\ j\in C_i\setminus C'_i}},
   \end{equation*}
and then $\prod_{i\in S}\Delta_{m,e_i}(C_i)$ is a sum of terms of the form $\pm\prod_{i\in S}\Delta_{m,e'_i}(C'_i)$ times a polynomial, so we have proved the result.
\end{proof}

We are ready to prove the first part of Theorem~\ref{mainthm:extraction}.

\begin{thm}\label{thm:Amn(e)}
Let $I\subseteq\mathcal{R}_{m,n}$ be an $S_n$-invariant ideal. Let $f\in I$ be a polynomial of degree $d$, with highest homogeneous component $f_d$, and let $W:=\csupp(f_d)$. Let $p=\prod_{i\in S}\mathbf{x}_{\bullet,i}^{\balpha_i}$ be a monomial of $f_d$, where $S=\csupp(p)$, and set $e_i:=|\balpha_i|$ for $i\in S$, $\mathbf{e}:=(e_i)_{i\in S}$. Assume
    \begin{equation*}
        |W|+\sum_{i\in S}(N_{m,e_i}-1)\leq n.
    \end{equation*}
Then $\mathcal{A}_{m,n}(\mathbf{e})\subseteq I$.
\end{thm}

\begin{proof}
By Lemma~\ref{lem:equivhyp}, there exists a family $\mathbf{C}=(C_i)_{i\in S}$ as in Proposition~\ref{prop:extraction}. By Proposition~\ref{prop:extraction}, $\prod_{i\in S}\Delta_{m,e_i}(C_i)\in I$. Let $\mathbf{C}'$ be another family, then $C_i'=\sigma\cdot C_i$ for some $\sigma\in S_n$ and for all $i\in S$, and $\sigma\cdot\prod_{i\in S}\Delta_{m,e_i}(C_i)=\pm\prod_{i\in S}\Delta_{m,e_i}(\sigma\cdot C_i)$, since $\sigma$ permutes the columns. Since $I$ is $S_n$-invariant, all generators of $\mathcal{A}_{m,n}(\mathbf{e})$ are in $I$.
\end{proof}

The following example shows that the numerical condition in Theorem~\ref{thm:Amn(e)} cannot simply be omitted.
\begin{example}
    Consider, in $\mathcal{R}_{1,n}=\K[\mathbf{x}]$, $n\geq 3$, the ideal $I=\langle x_1+\cdots+x_n\rangle$, which is an $S_n$-invariant ideal. Consider $f=x_1+\cdots+x_n$, which has degree $d=1$ and coordinate support $W=\csupp(f)=[n]$, and take $p=x_1$, so $S=\{1\}$, $\mathbf{e}=(e_1)$, $e_1=1$. We have $|W|=n$, $N_{1,1}=2$, and \eqref{eq:freshindices} does not hold:
    \begin{equation*}
        n+1=|W|+N_{1,e_1}-1>n.
    \end{equation*}
    We have $\mathcal{A}_{1,n}((1))=\langle x_i-x_j\,\mid\,i\neq j\rangle$, but $x_i-x_j\notin I$.
\end{example}

\begin{remark}\label{rem:A1n=Ish(p)}
    For $p=\prod_{i\in S}x_i^{\alpha_i}\in\Mon(\mathcal{R}_{1,n})$, $S=\csupp(p)$, $\mathbf{e}=(\alpha_i)_{i\in S}$, $\mathcal{A}_{1,n}(\mathbf{e})=I_{\sh(p)}$. By definition, 
    \begin{equation*}
        \mathcal{A}_{1,n}(\mathbf{e})=\langle\prod_{i\in S}\Delta_{1,\alpha_i}(C_i)\,\mid\,C_i\subseteq[n],\,i\in S,\text{ pairwise disjoint, }|C_i|=\alpha_i+1\rangle.
    \end{equation*}
By Remark~\ref{rem:altpolm=1}, each $\prod_{i\in S}\Delta_{1,\alpha_i}(C_i)=\pm\spe_T$ for some $T\in\Tab(\sh(p))$, and conversely, to each tableau $T\in\Tab(\sh(p))$ corresponds the family $(C_i)_{i\in S}$ of its nontrivial columns, which are pairwise disjoint with $|C_i|=\alpha_i+1$, and $\pm\spe_T=\prod_{i\in S}\Delta_{1,\alpha_i}(C_i)$.
In particular, if $p=x_i^e$, $i\in[n]$,
\begin{equation*}
 I_{(n-e,1^e)}=\left\langle\Delta_{1,e}(C)\;\middle|\;C\subseteq[n],\ |C|=e+1\right\rangle.
\end{equation*}
\end{remark}
\begin{corollary}[Proposition~\ref{prop:MRVprop2}]\label{cor:m1}
Let $I\subseteq\mathcal{R}_{1,n}$ be an $S_n$-invariant ideal, and assume that there exists $f\in I$ of degree $d$, with highest homogeneous component $f_d$, such that $|\csupp(f_d)|+d\leq n$. Then $I_{\sh(p)}\subseteq I$ for every $p\in\Mon(f_d)$.    
\end{corollary}
\begin{proof}
    Let $p=\prod_{i\in S}x_i^{\alpha_i}$ where $S=\csupp(p)$, $W=\csupp(f_d)$. Let $\mathbf{e}=(\alpha_i)_{i\in S}$. Since $N_{1,\alpha_i}=\alpha_i+1$ and $\sum_{i\in S}\alpha_i=d$, condition \eqref{eq:freshindices} becomes $|W|+d\leq n$, then applying Theorem~\ref{thm:Amn(e)}, $\mathcal{A}_{1,n}(\mathbf{e})=I_{\sh(p)}\subseteq I$ where we have used Remark~\ref{rem:A1n=Ish(p)}.
\end{proof}

\section{The varieties of alternant ideals}\label{sec:varieties}
In this section we describe the variety of an alternant ideal and the geometric meaning of Theorem~\ref{thm:Amn(e)}.

\begin{prop}\label{prop:VA}
Let $\mathbf{e}=(e_i)_{i\in S}$ with $\sum_{i\in S}N_{m,e_i}\leq n$, and let $P=(\mathbf{u}_{\bullet,1},\dots,\mathbf{u}_{\bullet,n})\in(\K^m)^n$. Then $P\in V(\mathcal{A}_{m,n}(\mathbf{e}))$ if and only if for every family $(C_i)_{i\in S}$ of pairwise disjoint subsets of $[n]$ with $|C_i|=N_{m,e_i}$ there exists $i\in S$ such that the coordinate points $\mathbf{u}_{\bullet,j}$, $j\in C_i$, of $P$ lie on a common hypersurface of degree at most $e_i$.
\end{prop}

\begin{proof}
Since $\mathcal{A}_{m,n}(\mathbf{e})$ is generated by  $\prod_{i\in S}\Delta_{m,e_i}(C_i)$, we have $P\in V(\mathcal{A}_{m,n}(\mathbf{e}))$ if and only if $\prod_{i\in S}\Delta_{m,e_i}(C_i)(P)=0$ for every such family and the product vanishes if and only if $\Delta_{m,e_i}(C_i)(P)=0$ for some $i\in S$, and by Remark~\ref{rem:unisolvent}, $\Delta_{m,e_i}(C_i)(P)=0$ if and only if the coordinate points $\mathbf{u}_{\bullet,j}$, $j\in C_i$, of $P$ lie on a common hypersurface of degree at most $e_i$.
\end{proof}

Theorem~\ref{thm:Amn(e)} and Proposition~\ref{prop:VA} together prove Theorem~\ref{mainthm:extraction}.

For $e\in\N_{>0}$ with $N_{m,e}\leq n$, let $\mathbf{e}:=(e)$.  Proposition~\ref{prop:VA} says that $P\in V(\mathcal{A}_{m,n}((e)))$ if and only if every $N_{m,e}$ of the coordinate points $\mathbf{u}_{\bullet,1},\dots,\mathbf{u}_{\bullet,n}$ lie on some hypersurface of degree at most $e$. The following proposition shows that one hypersurface contains all of them.

\begin{prop}[Hypersurface containment]\label{prop:oneblock}
Let $e\in\N_{>0}$ with $N_{m,e}\leq n$, and let $P\in(\K^m)^n$ with coordinate points $\mathbf{u}_{\bullet,1},\dots,\mathbf{u}_{\bullet,n}$. Then $P\in V(\mathcal{A}_{m,n}((e)))$ if and only if the coordinate points $\mathbf{u}_{\bullet,1},\dots,\mathbf{u}_{\bullet,n}$ lie on a common hypersurface of degree at most $e$.
\end{prop}
\begin{proof}
The ideal $\mathcal{A}_{m,n}((e))$ is generated by the alternants $\Delta_{m,e}(C)$, $C\subseteq[n]$ with $|C|=N_{m,e}$, which are the maximal minors of $\mathcal{E}_{m,e}([n])$. Therefore $P\in V(\mathcal{A}_{m,n}((e)))$ if and only if all maximal minors of $\mathcal{E}_{m,e}([n])(P)$ vanish, if and only if $\rank\mathcal{E}_{m,e}([n])(P)<N_{m,e}$, and by Remark~\ref{rem:unisolvent} for $C=[n]$, this happens if and only if the coordinate points $\mathbf{u}_{\bullet,1},\dots,\mathbf{u}_{\bullet,n}$ lie on a common hypersurface of degree at most $e$.
\end{proof}

For an $S_n$-invariant ideal $I$, and for $f$, $p$ and $\mathbf{e}$ as in Theorem~\ref{thm:Amn(e)}, since $\mathcal{A}_{m,n}(\mathbf{e})\subseteq I$ by Theorem~\ref{thm:Amn(e)}, we have $V(I)\subseteq V(\mathcal{A}_{m,n}(\mathbf{e}))$. That is, by Proposition~\ref{prop:VA}, for every $P\in V(I)$ and every family $(C_i)_{i\in S}$ as in Definition~\ref{def:A}, the coordinate points of $P$ indexed by some $C_i$ lie on a common hypersurface of degree at most $e_i$. If $S=\{i\}$, then $e_i=d$, \eqref{eq:freshindices} becomes $|W|+N_{m,d}-1\leq n$, and by Proposition~\ref{prop:oneblock}, all coordinate points of every $P\in V(I)$ lie on a common hypersurface of degree at most $d$.

\begin{corollary}\label{cor:dim}
    If $\K$ is algebraically closed, and under the assumptions of Proposition~\ref{prop:oneblock},
    \begin{equation*}
        \dim(V(\mathcal{A}_{m,n}((e))))= n(m-1)+N_{m,e}-1.
    \end{equation*}
    Equivalently,
    \begin{equation*}
        \codim(V(\mathcal{A}_{m,n}((e))))= n-N_{m,e}+1.
    \end{equation*}
\end{corollary}
\begin{proof}
Given $g\in\K[t_1,\dots,t_m]$, $g\neq0$ and $\deg(g)\leq e$, let $[g]\in\mathbb{P}^{N_{m,e}-1}$ be its projective class, and consider the incidence correspondence
    \begin{equation*}
        \mathcal{Z}_{m,n,e}:=\{([g],\mathbf{u}_{\bullet,1},\dots,\mathbf{u}_{\bullet,n}) \in \mathbb{P}^{N_{m,e}-1}\times (\K^m)^n: \,g(\mathbf{u}_{\bullet,j})=0\text{ for every }j\}. \end{equation*}
   
    For a fixed nonzero polynomial $g$, the hypersurface $V(g)\subseteq\K^m$ has dimension at most $m-1$. Therefore,
    \begin{equation*}
        \dim(\mathcal{Z}_{m,n,e})\leq N_{m,e}-1+n(m-1),
    \end{equation*}
    and projecting onto $(\K^m)^n$ gives $\dim(V(\mathcal{A}_{m,n}((e))))\leq n(m-1)+N_{m,e}-1$, since the image of $\mathcal{Z}_{m,n,e}$ is $V(\mathcal{A}_{m,n}((e)))$ by Proposition~\ref{prop:oneblock}.
    
    On the other hand, $V(\mathcal{A}_{m,n}((e)))$ is the set of points where the $N_{m,e}\times n$ matrix $\mathcal{E}_{m,e}([n])$ has rank less than $N_{m,e}$, and every irreducible component of such a set has codimension at most $n-N_{m,e}+1$ \cite[Theorem~3]{EagonNorthcott1962}. It is nonempty (take all coordinate points equal), so together with the bound above it is equidimensional of codimension exactly $n-N_{m,e}+1$.
\end{proof}
\begin{remark}\label{rem:CM}
    By Corollary~\ref{cor:dim}, the ideal of maximal minors $\mathcal{A}_{m,n}((e))$ has the generic codimension $n-N_{m,e}+1$. Then \cite[Theorem~2]{EagonNorthcott1962} gives a free resolution of $\mathcal{R}_{m,n}/\mathcal{A}_{m,n}((e))$ of length $n-N_{m,e}+1$ and the projective dimension of $\mathcal{R}_{m,n}/\mathcal{A}_{m,n}((e))$ is $n-N_{m,e}+1$. Since the projective dimension equals the codimension, $\mathcal{R}_{m,n}/\mathcal{A}_{m,n}((e))$ is Cohen--Macaulay.

    This recovers the case $m=1$. By Remark~\ref{rem:A1n=Ish(p)}, $\mathcal{A}_{1,n}((e))=I_{(n-e,1^e)}$, and it was shown in \cite{WatanabeYanagawa2019} that $\mathcal{R}_{1,n}/I_{(n-e,1^e)}$ is Cohen--Macaulay.
\end{remark}

\section{Alternant ideals and diagonal Specht ideals}\label{sec:specht}

We have seen that diagonal Specht ideals and alternant ideals are two generalizations of the Specht ideals in $\mathcal{R}_{1,n}$. In this section we will see how these two constructions are related. Fix a total order $<$ on $\N^m$ refining the degree. Then, for every $e\in\N_{>0}$, the first $N_{m,e}$ elements of $\N^m$ in this order are the elements of $\mathcal{B}_{m,e}$. From now on in this section, $\K$ is algebraically closed and of characteristic $0$.

For $\lambda\vdash n$ and $T\in\Tab(\lambda)$, the \emph{column stabilizer} $C(T)$ and the \emph{row stabilizer} $R(T)$ of $T$ are the subgroups of $S_n$ consisting of the permutations that permute the entries within each column, respectively within each row, of $T$.
\begin{definition}
Let $T\in\Tab(\lambda)$. The \emph{column antisymmetrizer} and \emph{row symmetrizer} of $T$ are, respectively,
\begin{equation*}
\alpha(T):=\sum_{\tau\in C(T)}\sgn(\tau)\tau, \qquad \beta(T):=\sum_{\sigma\in R(T)}\sigma\in\K[S_n].
\end{equation*}
The \emph{Young symmetrizer} associated to $T$ is
\begin{equation*}
\varepsilon_T:=\alpha(T)\beta(T).
\end{equation*}
\end{definition}
Note that $\alpha(T)=\alpha_{\mathbf{C}}$ for the family $\mathbf{C}$ of the nontrivial columns of $T$, which we call the \emph{family associated to $T$}. We also say that $T$ is a \emph{tableau associated to $\mathbf{C}$}.
\begin{prop}[{\cite[Proposition~3.9]{escofet2026diagonalspechtidealsvarieties}}]\label{prop:generators}
Let $\lambda\vdash n$. Then $I_\lambda=\langle\varepsilon_T\cdot p\,\mid\,p\in\Mon(\mathcal{R}_{m,n}),\,T\in\Tab(\lambda)\rangle$.
\end{prop}

For $r\geq1$, let $w(r)$ be the degree of the $r$-th smallest element of $\N^m$. Since the order refines the degree, $w(r)=j$ if and only if $N_{m,j-1}<r\leq N_{m,j}$, with the convention $N_{m,-1}:=0$. We call $w(r)$ the \emph{weight} of row $r$, and $\sum_{r=1}^{N_{m,e}}w(r)=D_{m,e}$.

\begin{prop}[{\cite[Proposition~5.23]{escofet2026diagonalspechtidealsvarieties}}]\label{prop:mindeg}
Let $\lambda=(\lambda_1,\dots,\lambda_\ell)\vdash n$. Then
\begin{equation}\label{eq:minimdeg}
D_\lambda:=\min_{\substack{f\in I_\lambda\\ f\neq 0}}\{\deg(f)\}=\sum_{r=1}^{\ell}w(r)\lambda_r.
\end{equation}
\end{prop}

\begin{definition}\label{def:xTE}
Let $\lambda\vdash n$, let $T\in\Tab(\lambda)$, and let $E$ be a filling of $\lambda$ with elements of $\N^m$. For a box $b$ of $\lambda$, we denote by $T(b)$ and $E(b)$ the entries of $T$ and $E$ in $b$, and we define the monomial
\begin{equation*}
\mathbf{x}_T^E:=\prod_{b\in\lambda}\mathbf{x}_{\bullet,T(b)}^{E(b)}.
\end{equation*}
The \emph{minimal filling} of $\lambda$ is the filling with the $r$-th smallest element of $\N^m$ in each box in row $r$ \cite[Section~5.3.1]{escofet2026diagonalspechtidealsvarieties}.
\end{definition}
In particular, when $E$ is the minimal filling of $\lambda$, $0\neq\varepsilon_T\cdot\mathbf{x}_T^E\in I_\lambda$ realizes the minimum degree in $I_\lambda$ (see the proof of Proposition~\ref{prop:mindeg} in \cite{escofet2026diagonalspechtidealsvarieties}).
\begin{example}
   Consider, in $\mathcal{R}_{2,5}$, $\lambda=(2,2,1)$, denote $(a,b)\in\N^2$ as $ab$ and consider the order $00<10<01<20<11<02<\cdots$ on $\N^2$. Let     $A$ be the \emph{superstandard tableau} of shape $\lambda$, and $E$ be the minimal filling of $\lambda$:
    \begin{equation*}
        A=\begin{ytableau}
        1 & 2\\
        3 & 4\\
        5
        \end{ytableau},\qquad
        E=\begin{ytableau}
        00 & 00\\
        10 & 10\\
        01
        \end{ytableau},\qquad\text{then}\qquad  \mathbf{x}_A^E=x_3x_4y_5.
    \end{equation*}
\end{example}
\begin{corollary}\label{cor:mindegspan}
Let $\lambda\vdash n$. The minimum degree component of $I_\lambda$ is spanned by $\{\varepsilon_T\cdot q\,\mid\,T\in\Tab(\lambda),\,q\in\Mon_{D_\lambda}(\mathcal{R}_{m,n})\}$.
\end{corollary}
\begin{proof}
    By Proposition~\ref{prop:generators}, $I_\lambda$ is generated by the $\varepsilon_T\cdot q$, which are $0$ or homogeneous polynomials of degree $\deg(q)\geq D_\lambda$ by \eqref{eq:minimdeg}.
\end{proof}
\begin{definition}\label{def:shape}
Let $S$ be a finite index set, and let $\mathbf{e}=(e_i)_{i\in S}$ with $e_i\in\N_{>0}$ and $\sum_{i\in S}N_{m,e_i}\leq n$. We define the \emph{shape of $\mathbf{e}$} as the partition $\sh(\mathbf{e})\vdash n$ which has columns of length $N_{m,e_i}$ for $i\in S$, and $n-\sum_{i\in S}N_{m,e_i}$ columns of length $1$, arranged in order of decreasing length.

For $p=\prod_{i\in S}\mathbf{x}_{\bullet,i}^{\balpha_i}\in\Mon(\mathcal{R}_{m,n})$ with $S=\csupp(p)$ and $\mathbf{e}=(|\balpha_i|)_{i\in S}$ such that $\sum_{i\in S}N_{m,e_i}\leq n$, we define the \emph{shape of $p$} as $\sh(p):=\sh(\mathbf{e})$.
\end{definition}

For $m=1$, $\sh(p)$ is the shape of $p$ of Definition~\ref{def:sh(p)}, since $N_{1,e_i}=e_i+1$.

\begin{example}
    Consider, as in Example~\ref{ex:A}, the monomials $p_1=x_1^2x_3$ and $p_2=x_1y_1x_3$ in $\mathcal{R}_{2,10}$. Then $S=\{1,3\}$, $\mathbf{e}=(e_1,e_3)$, with $e_1=2$, $e_3=1$, and $N_{2,2}=6$, $N_{2,1}=3$. Since $N_{2,2}+N_{2,1}\leq 10$, $\sh(p_1)=\sh(p_2)=\sh(\mathbf{e})$ is defined. We have $n-\sum_{i\in S}N_{2,e_i}=1$ and 
    \begin{equation*}
        \sh(\mathbf{e})=(6,3,1)^\perp=(3,2,2,1,1,1).
    \end{equation*}
\end{example}

\begin{lemma}\label{lem:De=Dsh(e)}
    Let $\mathbf{e}=(e_i)_{i\in S}$ with $\sum_{i\in S}N_{m,e_i}\leq n$. Then $D_{\mathbf{e}}=D_{\sh(\mathbf{e})}$.
\end{lemma}
\begin{proof}
    Let $\ell=\len(\sh(\mathbf{e}))$. By Proposition~\ref{prop:mindeg}, 
    \begin{equation*}
        D_{\sh(\mathbf{e})}=\sum_{r=1}^\ell w(r)\sh(\mathbf{e})_r,
    \end{equation*}
    where $\sh(\mathbf{e})_r$ is the number of columns of $\sh(\mathbf{e})$ of length at least $r$. We have $\sh(\mathbf{e})_r=|\{k\mid{\sh(\mathbf{e})^\perp}_k\geq r\}|$, and
    \begin{equation*}
        D_{\sh(\mathbf{e})}=\sum_{r=1}^{\ell}w(r)|\{k\mid{\sh(\mathbf{e})^\perp}_k\geq r\}|=\sum_{k=1}^{\sh(\mathbf{e})_1}\sum_{r=1}^{{\sh(\mathbf{e})^\perp}_k}w(r)=\sum_{i\in S}\sum_{r=1}^{N_{m,e_i}}w(r)=D_{\mathbf{e}},
    \end{equation*}
    where we have used $w(1)=0$, $\sum_{r=1}^{N_{m,e_i}}w(r)=D_{m,e_i}$ and the definition of $D_{\mathbf{e}}$ (see Definition~\ref{def:A}).
\end{proof}
\begin{lemma}\label{lem:degDe}
Let $\mathbf{C}=(C_i)_{i\in S}$ be a family of pairwise disjoint subsets of $[n]$ with $|C_i|=N_{m,e_i}$, and let $v\in\Mon_{D_{\mathbf{e}}}(\mathcal{R}_{m,n})$. Then $\alpha_{\mathbf{C}}\cdot v$ is either $0$ or $\pm\prod_{i\in S}\Delta_{m,e_i}(C_i)$.
\end{lemma}
\begin{proof}
Suppose $\alpha_{\mathbf{C}}\cdot v\neq0$, then by Lemma~\ref{lem:degbound} $\csupp(v)\subseteq\bigcup_{i\in S}C_i$ and, for every $i\in S$, the multiexponents of $v$ at the indices of $C_i$ are exactly the elements of $\mathcal{B}_{m,e_i}$. By Corollary~\ref{cor:alternant} with $v'=1$, $\alpha_{\mathbf{C}}\cdot v=\pm\prod_{i\in S}\Delta_{m,e_i}(C_i)$.
\end{proof}
\begin{thm}\label{thm:genmindeg}
Let $\mathbf{e}=(e_i)_{i\in S}$ with $\sum_{i\in S}N_{m,e_i}\leq n$. Then $\mathcal{A}_{m,n}(\mathbf{e})=\langle (I_{\sh(\mathbf{e})})_{D_{\mathbf{e}}}\rangle$.
\end{thm}
\begin{proof}
By Lemma~\ref{lem:De=Dsh(e)}, $D_{\sh(\mathbf{e})}=D_{\mathbf{e}}$. Since $\mathcal{A}_{m,n}(\mathbf{e})$ is generated in degree $D_{\mathbf{e}}$, it is enough to show that $(I_{\sh(\mathbf{e})})_{D_{\mathbf{e}}}=(\mathcal{A}_{m,n}(\mathbf{e}))_{D_{\mathbf{e}}}$. By Corollary~\ref{cor:mindegspan}, $(I_{\sh(\mathbf{e})})_{D_{\mathbf{e}}}=\Span(\varepsilon_T\cdot q\,\mid\,T\in\Tab(\sh(\mathbf{e})),\,q\in\Mon_{D_{\sh(\mathbf{e})}}(\mathcal{R}_{m,n}))$.

Let $\mathbf{C}=(C_i)_{i\in S}$ be a family of pairwise disjoint subsets of $[n]$ with $|C_i|=N_{m,e_i}$, let $T\in\Tab(\sh(\mathbf{e}))$ be a tableau whose columns of length $N_{m,e_i}$ are filled with $C_i$, $i\in S$, and let $E$ be the minimal filling of $\sh(\mathbf{e})$. 
Consider the monomial $\mathbf{x}_T^E$. Since $\sigma\cdot\mathbf{x}_T^E=\mathbf{x}_T^E$ for all $\sigma\in R(T)$, $\beta(T)\mathbf{x}_T^E=|R(T)|\mathbf{x}_T^E$. The multiexponents of $\mathbf{x}_T^E$ at the indices of $C_i$ are the elements of $\mathcal{B}_{m,e_i}$, and $\csupp(\mathbf{x}_T^E)\subseteq\bigcup_{i\in S}C_i$, so by Corollary~\ref{cor:alternant} with $v'=1$,
\begin{equation}\label{eq:deltaepsilon}
\prod_{i\in S}\Delta_{m,e_i}(C_i)=\pm\alpha_{\mathbf{C}}\cdot\mathbf{x}_T^E=\pm\frac{1}{|R(T)|}\,\varepsilon_T\cdot\mathbf{x}_T^E,
\end{equation}
and since $\varepsilon_T\cdot\mathbf{x}_T^E\in (I_{\sh(\mathbf{e})})_{D_{\sh(\mathbf{e})}}$ by Corollary~\ref{cor:mindegspan}, we have $(\mathcal{A}_{m,n}(\mathbf{e}))_{D_{\mathbf{e}}}\subseteq(I_{\sh(\mathbf{e})})_{D_{\mathbf{e}}}$.

Let $q\in\Mon_{D_{\mathbf{e}}}(\mathcal{R}_{m,n})$, $T\in\Tab(\sh(\mathbf{e}))$, and let $\mathbf{C}=(C_i)_{i\in S}$ be the family of its nontrivial columns. Then
\begin{equation*}
\varepsilon_T\cdot q=\alpha(T)\beta(T)\cdot q=\sum_{\sigma\in R(T)}\alpha_{\mathbf{C}}\cdot(\sigma\cdot q),
\end{equation*}
where each $\sigma\cdot q$ is a monomial of degree $D_{\mathbf{e}}=\sum_{i\in S}D_{m,e_i}$, so by Lemma~\ref{lem:degDe}, $\alpha_{\mathbf{C}}\cdot(\sigma\cdot q)$ is either $0$ or $\pm\prod_{i\in S}\Delta_{m,e_i}(C_i)$. Therefore $\varepsilon_T\cdot q\in(\mathcal{A}_{m,n}(\mathbf{e}))_{D_{\mathbf{e}}}$, and $(I_{\sh(\mathbf{e})})_{D_{\mathbf{e}}}\subseteq(\mathcal{A}_{m,n}(\mathbf{e}))_{D_{\mathbf{e}}}$.
\end{proof}
\begin{remark}\label{rem:multone}
Let $\mathbf{e}=(e_i)_{i\in S}$ with $\sum_{i\in S}N_{m,e_i}\leq n$. By \cite[Theorem~3]{Orellana_Zabrocki_2020} in the case $m'=0$, and with our order $<$, the multiplicity of $S^{\sh(\mathbf{e})}$ in $(\mathcal{R}_{m,n})_{D_{\sh(\mathbf{e})}}$ is the number of fillings of $\sh(\mathbf{e})$ with elements of $\N^m$ of total degree $D_{\sh(\mathbf{e})}$ that weakly increase in each row and strictly increase in each column, for $<$. Entries in each column are distinct because they strictly increase, then by Remark~\ref{rem:mindeg} and since the total degree is $D_{\sh(\mathbf{e})}$, there is exactly one such filling, the minimal one. Therefore $S^{\sh(\mathbf{e})}$ appears with multiplicity one in $(\mathcal{R}_{m,n})_{D_{\sh(\mathbf{e})}}$.
\end{remark}
\begin{corollary}\label{cor:oneSlambda}
    Let $\mathbf{e}=(e_i)_{i\in S}$ with $\sum_{i\in S}N_{m,e_i}\leq n$. Then $(\mathcal{A}_{m,n}(\mathbf{e}))_{D_{\sh(\mathbf{e})}}\cong S^{\sh(\mathbf{e})}$.
\end{corollary}
\begin{proof}
    By Theorem~\ref{thm:genmindeg}, $(\mathcal{A}_{m,n}(\mathbf{e}))_{D_{\sh(\mathbf{e})}}=(I_{\sh(\mathbf{e})})_{D_{\sh(\mathbf{e})}}$, and $(I_{\sh(\mathbf{e})})_{D_{\sh(\mathbf{e})}}=(\mathcal{R}_{m,n,\sh(\mathbf{e})})_{D_{\sh(\mathbf{e})}}$ by \cite[Remark~5.25]{escofet2026diagonalspechtidealsvarieties}. Therefore $(\mathcal{A}_{m,n}(\mathbf{e}))_{D_{\sh(\mathbf{e})}}\cong S^{\sh(\mathbf{e})}$ by Remark~\ref{rem:multone}.
\end{proof}

\begin{definition}
    Let $\mathbf{e}=(e_i)_{i\in S}$ with $\sum_{i\in S}N_{m,e_i}\leq n$, and let $T\in\Tab(\sh(\mathbf{e}))$ with nontrivial columns $(C_i)_{i\in S}$. We define the \emph{alternant polynomial} of $T$ as $\Delta_T:=\prod_{i\in S}\Delta_{m,e_i}(C_i)$, where the entries of $C_i$ are ordered from top to bottom in the column of $T$ and $\mathcal{B}_{m,e_i}$ is ordered by $<$.
\end{definition}

\begin{prop}\label{prop:mingens}
    Let $\mathbf{e}=(e_i)_{i\in S}$ with $\sum_{i\in S}N_{m,e_i}\leq n$. The ideal $\mathcal{A}_{m,n}(\mathbf{e})$ is minimally generated by $\{\Delta_T\,\mid\,T\in\SYT(\sh(\mathbf{e}))\}$.
\end{prop}
\begin{proof}
    By Corollary~\ref{cor:oneSlambda}, and since $\mathcal{A}_{m,n}(\mathbf{e})$ is generated in degree $D_{\sh(\mathbf{e})}$, a minimal generating set of $\mathcal{A}_{m,n}(\mathbf{e})$ has cardinality $\dim(S^{\sh(\mathbf{e})})=|\SYT(\sh(\mathbf{e}))|$ (see \cite{S01}). Let $E$ be the minimal filling of shape $\sh(\mathbf{e})$. By \eqref{eq:deltaepsilon}, $\mathcal{A}_{m,n}(\mathbf{e})=\langle\varepsilon_T\cdot \mathbf{x}_T^E\,\mid\,T\in\Tab(\sh(\mathbf{e}))\rangle$, and by~\cite[Proposition~3.6]{Gillespie2024}, $\mathcal{A}_{m,n}(\mathbf{e})=\langle\varepsilon_T\cdot \mathbf{x}_T^E\,\mid\,T\in\SYT(\sh(\mathbf{e}))\rangle$. By \eqref{eq:deltaepsilon}, $\varepsilon_T\cdot\mathbf{x}_T^E=\pm|R(T)|\,\Delta_T$, so the $\Delta_T$ with $T\in\SYT(\sh(\mathbf{e}))$ form a minimal generating set.
\end{proof}

Theorem~\ref{thm:genmindeg}, Corollary~\ref{cor:oneSlambda} and Proposition~\ref{prop:mingens} together prove Theorem~\ref{mainthm:specht}.

\section{Invariant ideals in infinitely many variables}\label{sec:infty}

In this section we consider the ring $\mathcal{R}_{m,\infty}:=\K[x_{r,i}\mid r\in[m],\,i\in\N_{>0}]$ and the action of the infinite symmetric group $S_\infty:=\bigcup_{n\geq1}S_n$, the group of permutations of $\N_{>0}$ that move only finitely many indices, defined by
$\sigma\cdot\mathbf{x}_{\bullet,i}:=\mathbf{x}_{\bullet,\sigma(i)}$, where $\mathbf{x}_{\bullet,i}:=(x_{1,i},\dots,x_{m,i})^T$ as before. A point $P=(\mathbf{u}_{\bullet,i})_{i\in\N_{>0}}\in(\K^m)^\infty$ is a sequence of coordinate points in $\K^m$, and for an ideal $I\subseteq\mathcal{R}_{m,\infty}$ we write $V(I):=\{P\in(\K^m)^\infty\,\mid\,f(P)=0\text{ for all }f\in I\}$.

Every $f\in\mathcal{R}_{m,\infty}$ has finite coordinate support, so $\mathcal{R}_{m,\infty}=\bigcup_{n\geq1}\mathcal{R}_{m,n}$, and there are infinitely many indices outside $\csupp(f)$. If $I\subseteq\mathcal{R}_{m,\infty}$ is an $S_\infty$-invariant ideal, then $I\cap\mathcal{R}_{m,n}$ is an $S_n$-invariant ideal of $\mathcal{R}_{m,n}$ for every $n$.

\begin{definition}\label{def:Ainfty}
    Let $S$ be a finite index set, and $\mathbf{e}=(e_i)_{i\in S}$ be a family with $e_i\in\N_{>0}$. The \emph{alternant ideal} of type $\mathbf{e}$ in $\mathcal{R}_{m,\infty}$ is
\begin{equation*}
    \mathcal{A}_{m,\infty}(\mathbf{e}):=\left\langle\prod_{i\in S}\Delta_{m,e_i}(C_i)\;\middle|\;C_i\subseteq\N_{>0},\,i\in S,\text{ pairwise disjoint},\ |C_i|=N_{m,e_i}\right\rangle\subseteq\mathcal{R}_{m,\infty}.
\end{equation*}
\end{definition}
Every generator of $\mathcal{A}_{m,\infty}(\mathbf{e})$ is a generator of $\mathcal{A}_{m,n}(\mathbf{e})$ for all $n$ large enough, so
\begin{equation}\label{eq:Aunion}
    \mathcal{A}_{m,\infty}(\mathbf{e})=\bigcup_{n\geq\sum_{i\in S}N_{m,e_i}}\mathcal{A}_{m,n}(\mathbf{e}),
\end{equation}
an ascending union. In particular $\mathcal{A}_{m,\infty}(\mathbf{e})$ is $S_\infty$-invariant, and by Proposition~\ref{prop:e'}, $\mathcal{A}_{m,\infty}(\mathbf{e})\subseteq\mathcal{A}_{m,\infty}(\mathbf{e}')$ whenever $1\leq e_i'\leq e_i$ for all $i\in S$.

In $\mathcal{R}_{m,\infty}$ there are always enough indices outside the coordinate support of a polynomial, and Theorem~\ref{thm:Amn(e)} holds with no numerical condition. So we get directly: 
\begin{corollary}\label{cor:infinite}
    Let $I\subseteq\mathcal{R}_{m,\infty}$ be an $S_\infty$-invariant ideal. Let $f\in I$ be a nonzero polynomial of degree $d$, with highest homogeneous component $f_d$, and let $p=\prod_{i\in S}\mathbf{x}_{\bullet, i}^{\balpha_i}$ be a monomial of $f_d$, where $S=\csupp(p)$, and set $e_i:=|\balpha_i|$ for $i\in S$, $\mathbf{e}:=(e_i)_{i\in S}$. Then
    $\mathcal{A}_{m,\infty}(\mathbf{e})\subseteq  I$.
\end{corollary}
\begin{proof}
    Let $W:=\csupp(f_d)$, and let $n_0$ be such that $f\in\mathcal{R}_{m,n_0}$ and $n_0\geq|W|+\sum_{i\in S}(N_{m,e_i}-1)$. For every $n\geq n_0$, $I\cap\mathcal{R}_{m,n}$ is an $S_n$-invariant ideal of $\mathcal{R}_{m,n}$ that contains $f$, and \eqref{eq:freshindices} holds, so by Theorem~\ref{thm:Amn(e)}
    \begin{equation*}
        \mathcal{A}_{m,n}(\mathbf{e})\subseteq I\cap\mathcal{R}_{m,n}\subseteq I.
    \end{equation*}
    By \eqref{eq:Aunion}, $\mathcal{A}_{m,\infty}(\mathbf{e})=\bigcup_{n\geq n_0}\mathcal{A}_{m,n}(\mathbf{e})\subseteq I$.
\end{proof}

The description of the varieties in Section~\ref{sec:varieties} carries over to $(\K^m)^\infty$. For one block it says again that all coordinate points lie on one hypersurface, and for several blocks this holds up to finitely many coordinate points.

\begin{prop}\label{prop:Vinfty}
Let $\mathbf{e}=(e_i)_{i\in S}$ with $S\neq\emptyset$ and $e_i\in\N_{>0}$, and let $P=(\mathbf{u}_{\bullet,j})_{j\in\N_{>0}}\in(\K^m)^\infty$.
\begin{enumerate}[(1)]
    \item $P\in V(\mathcal{A}_{m,\infty}(\mathbf{e}))$ if and only if for every family $(C_i)_{i\in S}$ of pairwise disjoint subsets of $\N_{>0}$ with $|C_i|=N_{m,e_i}$ there exists $i\in S$ such that the coordinate points $\mathbf{u}_{\bullet,j}$, $j\in C_i$, lie on a common hypersurface of degree at most $e_i$.
    \item For $e\in\N_{>0}$, $P\in V(\mathcal{A}_{m,\infty}((e)))$ if and only if all coordinate points $\mathbf{u}_{\bullet,j}$, $j\in\N_{>0}$, lie on a common hypersurface of degree at most $e$.
    \item If $P\in V(\mathcal{A}_{m,\infty}(\mathbf{e}))$, then there exists a finite set $F\subseteq\N_{>0}$ with
    \begin{equation*}
        |F|\leq\sum_{i\in S}N_{m,e_i}-\max_{i\in S}N_{m,e_i}
    \end{equation*}
    such that the coordinate points $\mathbf{u}_{\bullet,j}$, $j\notin F$, lie on a common hypersurface of degree at most $\max_{i\in S}e_i$.
\end{enumerate}
\end{prop}
\begin{proof}
(1) is proved as Proposition~\ref{prop:VA}.

(2) If all coordinate points lie on a common hypersurface of degree at most $e$, then $\Delta_{m,e}(C)(P)=0$ for every $C$ by Remark~\ref{rem:unisolvent}. Conversely, let $P\in V(\mathcal{A}_{m,\infty}((e)))$, and for $n\geq N_{m,e}$ let $L_n\subseteq\K[t_1,\dots,t_m]$ be the vector space of polynomials of degree at most $e$ that vanish at $\mathbf{u}_{\bullet,1},\dots,\mathbf{u}_{\bullet,n}$. Since $(\mathbf{u}_{\bullet,1},\dots,\mathbf{u}_{\bullet,n})\in V(\mathcal{A}_{m,n}((e)))$, we have $L_n\neq0$ by Proposition~\ref{prop:oneblock}. The spaces $L_n$ form a descending chain of subspaces of a finite-dimensional vector space, so there is $n_0$ with $L_n=L_{n_0}$ for all $n\geq n_0$, and every nonzero $g\in L_{n_0}$ vanishes at all coordinate points of $P$.

(3) Write $S=\{1,\dots,s\}$ with $e_s=\max_{i\in S}e_i$, and let $k\geq0$ be maximal such that there exist pairwise disjoint sets $C_1,\dots,C_k\subseteq\N_{>0}$ with $|C_i|=N_{m,e_i}$ and $\Delta_{m,e_i}(C_i)(P)\neq0$ for $i\leq k$. Since $P\in V(\mathcal{A}_{m,\infty}(\mathbf{e}))$, we have $k<s$. Let $F:=C_1\cup\dots\cup C_k$, so that $|F|\leq\sum_{i<s}N_{m,e_i}$. By the maximality of $k$, $\Delta_{m,e_{k+1}}(C)(P)=0$ for every $C\subseteq\N_{>0}\setminus F$ with $|C|=N_{m,e_{k+1}}$. Applying (2) to the sequence $(\mathbf{u}_{\bullet,j})_{j\notin F}$, the coordinate points $\mathbf{u}_{\bullet,j}$, $j\notin F$, lie on a common hypersurface of degree at most $e_{k+1}\leq e_s$.
\end{proof}

For an $S_\infty$-invariant ideal $I$ and $f$, $p$, $\mathbf{e}$ as in Corollary~\ref{cor:infinite}, we have $V(I)\subseteq V(\mathcal{A}_{m,\infty}(\mathbf{e}))$, so for every $P\in V(I)$ all but at most $\sum_{i\in S}N_{m,e_i}-\max_{i\in S}N_{m,e_i}$ of the coordinate points of $P$ lie on a common hypersurface of degree at most $\max_{i\in S}e_i\leq d$. For prime ideals no coordinate points have to be removed.

\begin{corollary}\label{cor:primes}
Let $\fP\subsetneq\mathcal{R}_{m,\infty}$ be a nonzero $S_\infty$-invariant prime ideal, and let $f\in\fP$, $d$, $p$ and $\mathbf{e}=(e_i)_{i\in S}$ be as in Corollary~\ref{cor:infinite}. Then $\mathcal{A}_{m,\infty}((e_i))\subseteq\fP$ for some $i\in S$. In particular $\mathcal{A}_{m,\infty}((d))\subseteq\fP$, and for every $P\in V(\fP)$ all coordinate points of $P$ lie on a common hypersurface of degree at most $d$.
\end{corollary}
\begin{proof}
Since $\fP\neq\mathcal{R}_{m,\infty}$, $f$ is not constant and $S\neq\emptyset$. Fix a family $(C_i)_{i\in S}$ of pairwise disjoint subsets of $\N_{>0}$ with $|C_i|=N_{m,e_i}$. By Corollary~\ref{cor:infinite}, $\prod_{i\in S}\Delta_{m,e_i}(C_i)\in\fP$, and since $\fP$ is prime, $\Delta_{m,e_i}(C_i)\in\fP$ for some $i\in S$. Every $C\subseteq\N_{>0}$ with $|C|=N_{m,e_i}$ is of the form $C=\sigma\cdot C_i$ for some $\sigma\in S_\infty$, and $\Delta_{m,e_i}(C)=\pm\,\sigma\cdot\Delta_{m,e_i}(C_i)\in\fP$, so $\mathcal{A}_{m,\infty}((e_i))\subseteq\fP$. Since $e_i\leq d$, Proposition~\ref{prop:e'} gives $\mathcal{A}_{m,\infty}((d))\subseteq\mathcal{A}_{m,\infty}((e_i))$, and the last statement follows from Proposition~\ref{prop:Vinfty}(2).
\end{proof}

\begin{remark}\label{rem:m1chain}
Let $m=1$. Since $\Delta_{1,e}(C)=\pm\prod_{i<j\text{ in }C}(x_j-x_i)$, in the situation of Corollary~\ref{cor:primes} we get $x_j-x_i\in\fP$ for some $i\neq j$, and hence for all $i\neq j$. So every nonzero $S_\infty$-invariant prime ideal of $\mathcal{R}_{1,\infty}$ contains
\begin{equation*}
    \mathcal{A}_{1,\infty}((1))=\langle x_i-x_j\,\mid\,i\neq j\rangle,
\end{equation*}
the ideal of the constant sequences. Since $\mathcal{R}_{1,\infty}/\mathcal{A}_{1,\infty}((1))\cong\K[t]$, for $\K$ algebraically closed the $S_\infty$-invariant prime ideals of $\mathcal{R}_{1,\infty}$ are $0$, $\mathcal{A}_{1,\infty}((1))$ and $\langle x_i-a\,\mid\,i\in\N_{>0}\rangle$ for $a\in\K$, which is \cite[Example~3.13]{KUMMER202528}. In particular, a chain of $S_\infty$-invariant prime ideals in $\mathcal{R}_{1,\infty}$ consists of at most three ideals. The next example shows that this fails for $m\geq2$.
\end{remark}
\begin{example}[{\cite[Example~3.20]{KUMMER202528}}]\label{ex:KR}
    We assume, as in \cite{KUMMER202528}, that $\K$ is algebraically closed and uncountable, and let $m\geq2$. Note that  $m$ and $e$ here  are $n$ and $d$ in \cite{KUMMER202528}. For $e\geq1$ let
    \begin{equation*}
        \Sigma_e:=\{([g],\mathbf{u})\in\mathbb{P}^{N_{m,e}-1}\times\K^m\,:\,g(\mathbf{u})=0\}
    \end{equation*}
    be the incidence correspondence $\mathcal{Z}_{m,1,e}$ of the proof of Corollary~\ref{cor:dim}, and let $X_e\subseteq(\K^m)^\infty$ be the set of points whose coordinate points lie on a common hypersurface of degree at most $e$. This is the set denoted by $\operatorname{Seq}(\Sigma_e)$ in \cite{KUMMER202528}. By Proposition~\ref{prop:Vinfty}(2),
    \begin{equation*}
        X_e=V(\mathcal{A}_{m,\infty}((e))).
    \end{equation*}
    The projection $\Sigma_e\to\mathbb{P}^{N_{m,e}-1}$ is flat, and its fibre over a general $[g]$ is a hypersurface of degree $e$ in $\K^m$, which is irreducible because $m\geq2$. By \cite[Theorem~3.18]{KUMMER202528} this implies that $X_e$ is irreducible, that is, its vanishing ideal $\fP_e:=\{f\in\mathcal{R}_{m,\infty}\,\mid\,f(P)=0\text{ for all }P\in X_e\}$ is an $S_\infty$-invariant prime ideal. Moreover
    \begin{equation*}
        \fP_e=\rad(\mathcal{A}_{m,\infty}((e))).
    \end{equation*}
    Indeed, if $f\in\mathcal{R}_{m,n}$ vanishes on $X_e$, then $f$ vanishes on $V(\mathcal{A}_{m,n}((e)))$, since by Proposition~\ref{prop:oneblock} every point $(\mathbf{u}_{\bullet,1},\dots,\mathbf{u}_{\bullet,n})$ of this variety extends to the point $(\mathbf{u}_{\bullet,1},\dots,\mathbf{u}_{\bullet,n},\mathbf{u}_{\bullet,n},\mathbf{u}_{\bullet,n},\dots)$ of $X_e$, and then $f\in\rad(\mathcal{A}_{m,n}((e)))$ by Hilbert's Nullstellensatz.

    Fewer than $N_{m,e+1}$ points of $\K^m$ always lie on a hypersurface of degree at most $e+1$, while $N_{m,e}<N_{m,e+1}$ general points of $\K^m$ lie on no hypersurface of degree at most $e$. Repeating the last of these points we obtain a point of $X_{e+1}\setminus X_e$, so $X_1\subsetneq X_2\subsetneq X_3\subsetneq\cdots$, and
    \begin{equation*}
        \fP_1\supsetneq\fP_2\supsetneq\fP_3\supsetneq\cdots
    \end{equation*}
    is an infinite strictly descending chain of $S_\infty$-invariant prime ideals. In the terminology of \cite{KUMMER202528}, the $\fP_e$ are fixed points $z_e$ of $\Spec(\mathcal{R}_{m,\infty})$ and this is the infinite specialization chain $\cdots\leadsto z_3\leadsto z_2\leadsto z_1$. It is the geometric counterpart of the chain of alternant ideals
    \begin{equation*}
        \mathcal{A}_{m,\infty}((1))\supseteq\mathcal{A}_{m,\infty}((2))\supseteq\mathcal{A}_{m,\infty}((3))\supseteq\cdots
    \end{equation*}
    given by Proposition~\ref{prop:e'}.

    Corollary~\ref{cor:primes} shows that every nonzero $S_\infty$-invariant prime ideal $\fP$ lies above this chain: if $\fP$ contains a nonzero polynomial of degree $d$, then $\mathcal{A}_{m,\infty}((d))\subseteq\fP$, and therefore $\fP_d\subseteq\fP$. On the other hand $\bigcap_{e\geq1}\fP_e=0$, since any $n$ points of $\K^m$ lie on a hypersurface of degree at most $e$ as soon as $N_{m,e}>n$, so that a polynomial in $\fP_e\cap\mathcal{R}_{m,n}$ vanishes on $(\K^m)^n$ and is therefore zero. Hence, in contrast to the case $m=1$ of Remark~\ref{rem:m1chain}, for $m\geq2$ there is no minimal nonzero $S_\infty$-invariant prime ideal: every nonzero $S_\infty$-invariant prime ideal $\fP$ contains some $\fP_d$, and $0\neq\fP_{d+1}\subsetneq\fP_d\subseteq\fP$.
\end{example}

\printbibliography
\end{document}